\documentclass[11pt,a4paper]{amsart}
\PassOptionsToPackage{dvipsnames}{xcolor}
\usepackage{amsmath,amsfonts}
\usepackage{graphicx}
\usepackage{amssymb}
\usepackage{amsthm}
\usepackage{yfonts}
\usepackage{kpfonts}
\usepackage{tikz-cd}
\usepackage{stmaryrd}
\usepackage{thm-restate}
\usepackage[percent]{overpic}

\usepackage{thmtools}
\usepackage{thm-restate}

\usepackage{hyperref}

\usepackage{mathtools}
\mathtoolsset{showonlyrefs}

\numberwithin{equation}{section}

\usepackage[usenames,dvipsnames]{pstricks}
\usepackage{epsfig}
\usepackage{rotating}
\usepackage{pst-plot}
\usepackage{pst-eps}
\usepackage{pst-grad}
\usepackage{pstricks-add}
\usepackage{lmodern}
\usepackage{xcolor}
\usepackage{graphicx}
\usepackage[top=3cm,bottom=3cm,left=3cm,right=3cm,a4paper]{geometry}

\usepackage{cite}

\newcommand{\qq}{{\mathbb Q}}

\newcommand{\cc}{{\mathbb C}}
\newcommand{\zz}{{\mathbb Z}}

\newcommand{\rr}{{\mathbb R}}
\newcommand{\af}{{\mathbb A}}
\newcommand{\pp}{{\mathbb P}}

\newcommand{\xdashrightarrow}[2][]{\ext@arrow 0359\rightarrowfill@@{#1}{#2}}

\newcommand{\OO}{\mathcal{O}}

\newcommand{\GL}{\text{GL}}

\theoremstyle{plain}
\newtheorem{theorem}{Theorem}[section]
\newtheorem{lemma}[theorem]{Lemma}
\newtheorem{proposition}[theorem]{Proposition}
\newtheorem{corollary}[theorem]{Corollary}

\theoremstyle{definition}
\newtheorem{remark}[theorem]{Remark}
\newtheorem{definition}[theorem]{Definition}
\newtheorem{example}[theorem]{Example}

\title[Euclidean distance degree]{The Euclidean distance degree of lightning self-attention}

\author[S. Mullane]{Scott Mullane}
\address{School of Mathematics and Statistics, University of Melbourne, Australia}
\email{{\tt mullanes@unimelb.edu.au}}

\newcommand{\EDdeg}{\operatorname{EDdeg}}
\newcommand{\Sing}{\operatorname{Sing}}
\newcommand{\Hinf}{H_\infty}
\newcommand{\Xbar}{\overline{X}}
\newcommand{\Qbar}{\overline{Q}_\beta}
\newcommand{\tr}{\operatorname{tr}}
\newcommand{\Span}{\operatorname{span}}
\newcommand{\sym}{\operatorname{sym}}

\newcommand{\coef}[1]{[h^{#1}]\,}

\begin{document}

%%%%%%%%%%%%%%%%
\begin{abstract}
We use classical complex algebraic geometry to compute the Euclidean distance degree of the decision boundary of a lightning self-attention layer with scalar rank-one weights, for every number of tokens $t$ and embedding dimension $d$. For general weights with nonzero readout bias, and the Frobenius metric, it is $3$, $9$ and $12$ for $t=1$, and $7$, $17$ and $20$ for $t\ge2$, where $d=1$, $d=2$ and $d\ge3$ respectively, in agreement with the numerical computations of Alexandr, Duan and Mont\'{u}far. Our strategy is to consider the projective closure of the boundary and to analyse the singularities and Euler characteristic of the locus added at infinity, allowing an application of the Euler characteristic formula of Maxim, Rodriguez and Wang.
\end{abstract}

\maketitle

%\setcounter
%\tableofcontents

%%%%%%%%%%%%%%%%
\section{Introduction}

%Opening paragraph - the overall aim is to understand the architecture rather that just use trial and error
The development of large language models has far outpaced our mathematical understanding of them. Architectural choices are guided largely by experiment, and even the reasons for the success of some of the simplest designs remain poorly understood. One approach to this problem is to study the constraints that an architecture imposes on the functions it can represent. In this paper we investigate the geometric consequences of one such constraint.

%Brief explanation of the setup
The architecture is a \emph{self-attention} layer, the building block of the transformer. Its input is a sequence of $t$ \emph{tokens}, each a vector in $\rr^d$. \emph{Lightning} self-attention omits the softmax normalisation of the attention weights. The layer is then a polynomial map, cubic in the $dt$ entries of the input \cite{HMK25}. A binary classifier built on such a layer assigns each input to one of two classes, and the two classes are separated by the \emph{decision boundary}, a cubic hypersurface $X\subset\rr^{dt}$. Exact robustness verification asks for the distance from an input $u$ to $X$: a perturbation of $u$ smaller than this distance does not change its class. The nearest point of $X$ is a critical point of the squared distance function $x\mapsto(x-u)\cdot(x-u)$ on $X$. The number of complex critical points, for general $u$, is the \emph{Euclidean distance degree} $\EDdeg(X)$, introduced by Draisma, Horobe\c{t}, Ottaviani, Sturmfels and Thomas \cite{DHOST16}. A method that enumerates all complex critical points must compute this many points, so $\EDdeg(X)$ measures the algebraic complexity of the problem. Alexandr, Duan and Mont\'{u}far proposed it for this purpose, and computed it numerically for decision boundaries of lightning self-attention \cite{ADM26a, ADM26c}.

%Specialise to scalar rank one model - give the result as a table t x d, compare to a general hypersurface formula DHOST, 
We determine this number when the layer has a single output and the attention matrix has rank one. We call this the \emph{scalar rank-one} model (Section~\ref{subsec:attention}). Our main result, Theorem~\ref{thm:main}, is that for general weights the ED degree of the decision boundary is
\begin{center}
\begin{tabular}{c|ccc}
 & $d=1$ & $d=2$ & $d\ge3$\\\hline
$t=1$ & $3$ & $9$ & $12$\\
$t\ge2$ & $7$ & $17$ & $20$
\end{tabular}
\end{center}
So the ED degree depends only on $\min(t,2)$ and $\min(d,3)$, and it stays bounded, however large $t$ and $d$ become. By contrast, a general cubic hypersurface in $\cc^{n}$ has ED degree $3(2^{n}-1)$ \cite{DHOST16}. For two tokens in dimension two this is $45$, versus $17$ for attention, for two tokens in dimension three it is $189$, versus $20$. Such a gap is typical of varieties that arise in applications. The value for a general variety is an upper bound, and the problem of interest is to compute how far a given variety falls below it \cite{MRW20b}. For attention the gap was observed numerically in \cite{ADM26a}.

%This answers the question of ADM26 - larger output dim or attention rank remain open - 
Our values agree with every entry of \cite[Table~2]{ADM26a} that has output dimension one and attention rank one, these entries have $dt\in\{4,6,8,9,10\}$. One remark made there needs a correction: for $t=1$ the value is $12$ for $d\ge3$, but at $(t,d)=(1,2)$, which lies outside their table, it is $9$ (Proposition~\ref{prop:9}). The cases of larger output dimension or attention rank computed in \cite{ADM26a} remain open. The metric here is the standard one. In the terminology of \cite{HR26} our values are therefore \emph{unit} ED degrees, and the word ``general'' refers to the weights of the network and not to the metric.

%Brief Strategy 
\subsection*{Strategy}
The proofs use classical complex algebraic geometry, and no computer calculation. The decision boundary is $X=V(b+g)\subset\cc^n$, where $n=dt$, $b$ is a nonzero constant and $g$ is a cubic form. In the scalar rank-one model $g=\ell h$ is the product of a linear form and a quadratic form. The starting point is a formula of Maxim, Rodriguez and Wang \cite{MRW20a}, which expresses the ED degree of a smooth affine variety as a signed Euler characteristic of the complement of a general sphere $Q_\beta$ (Theorem~\ref{thm:MRW}). We take the closures $\Xbar$ and $\Qbar$ in projective space $\pp^n$ and obtain the \emph{main identity} (Proposition~\ref{prop:master})
\[
\EDdeg(X)=(-1)^{n-1}\big[\chi(X)+\chi(\partial Y)-\chi(Y)\big],
\]
where $Y=\Xbar\cap\Qbar$ and $\partial Y$ is its part at infinity. All three terms are determined by the geometry at infinity. There $\Xbar$ meets the hyperplane at infinity in the cubic $V(G)$ defined by $g$, and every sphere meets it in the same quadric, the \emph{isotropic quadric} $\Omega$. The first term is computed from a cyclic triple covering $X\to\pp^{n-1}\setminus V(G)$. The second is the Euler characteristic of $V(G)\cap\Omega$. The third is the Euler characteristic of a complete intersection of a quadric and a cubic, which can be singular. Where the singular locus of $V(G)$ meets $\Omega$, as happens for attention when $t\ge2$ and $d\ge2$, both $\Xbar$ and $Y$ have transverse $A_2$ singularities, with local equation $bz^3+y_1y_2=0$ (Lemma~\ref{lem:A2}), and the formula of Parusi\'nski and Pragacz \cite{PP01} gives the correction to the Euler characteristic (Lemma~\ref{lem:correction}).

%Explain the need for the reduction
For large $t$ and $d$ the singularities at infinity are no longer of this type, and the identity cannot be evaluated directly (Remark~\ref{rem:whyreduce}). We therefore first reduce the dimension. The quadratic form $h$ is given by a self-adjoint operator with large eigenspaces: for $d\ge2$ each of its two nonzero eigenvalues has an eigenspace of dimension $t$, and its kernel has dimension $t(d-2)$. Let $\hat q$ be the gradient of $\ell$. In one eigenspace, the critical equation says that a scalar multiple of the component $x_i$ of the critical point is a linear combination of two known vectors, the components $u_i$ of the data and $\hat q_i$ of $\hat q$. If the scalar vanished, these two vectors would be dependent, and for general data they are not when the eigenspace has dimension at least two. So each eigenspace costs at most two coordinates (Lemma~\ref{lem:confinement}), and the kernel costs one. The two coordinates lie in a plane that changes with $u$, and Theorem~\ref{thm:stabilization} shows that one may count instead with general data on a single fixed plane. This reduces every $(t,d)$ to six base cases, in dimensions $1,2,2,3,4,5$, one for each entry of the table. This step is a transfer principle in the sense of \cite{DLOT17, BD18}: the boundary is stable under a group of isometries, and its ED degree equals that of a slice (Remark~\ref{rem:transfer}).

% Explain the gap 28=45-17 as coming from the three terms
The main identity also explains the gap. For $(t,d)=(2,2)$ the loss $45-17=28$ splits as $12+8+8$ according to the three terms: the cubic at infinity is reducible, it has special contact with the isotropic quadric, and every sphere section is singular at infinity (Section~\ref{sec:defect}).

\subsection*{Relation to earlier work}
The ingredients of the proof are not new. The formula of Maxim, Rodriguez and Wang, the cyclic covering, Bertini's theorem and the formula of Parusi\'nski and Pragacz are all in the literature, and the paper \cite{MRW20a} on the multiview variety uses the same tools: a smooth affine variety is regarded as an open subset of a projective closure, and the Euler characteristic of what is added at infinity is computed with a Whitney stratification and Milnor fibres. That paper treats one family, the affine multiview variety, compactified in a product of projective planes. We treat the hypersurfaces $V(b+g)$, compactified in $\pp^n$, and here the closure $\Xbar$ is itself singular. What is new is the main identity for these hypersurfaces, the local model at infinity, which shows why a node of the cubic at infinity becomes an $A_2$ singularity of $\Xbar$, and the values themselves, which were known only numerically. The reduction to six base cases applies a known transfer principle \cite{BD18} to the symmetries of the attention boundary (Remark~\ref{rem:transfer}). The defect formula of \cite{MRW20b} concerns smooth projective varieties and does not apply to $X$, but our correction term (Lemma~\ref{lem:correction}) is analogous to \cite[Corollary~1.9]{MRW20b}. There the defect is a transversal Milnor number times the generic ED degree of the singular locus, here the Milnor number multiplies an Euler characteristic of the singular locus. As a check of the method, we recover from the main identity the formula of \cite{DHOST16} for a general hypersurface of any degree (Proposition~\ref{prop:generalcubic}). Section~\ref{subsec:known} gives a fuller account of known results, including polyhedral methods and other ED degree problems for neural networks.

\subsection*{Organisation}
The paper is written for audiences in both machine learning and algebraic geometry, and the background is developed from the beginning. Section~\ref{sec:ED} defines the ED degree, describes lightning self-attention and its decision boundary, and states the main theorem. Section~\ref{sec:proj} recalls projective closures, the isotropic quadric and Bertini's theorem, and Section~\ref{sec:topology} recalls Euler characteristics, the Maxim--Rodriguez--Wang formula and the singularities we need. Section~\ref{sec:master} proves the main identity and analyses the singularities at infinity. Section~\ref{sec:reduction} reduces every $(t,d)$ to the six base cases, and Section~\ref{sec:computations} computes them and proves Theorem~\ref{thm:main}. Section~\ref{sec:defect} compares the attention boundary with a general cubic, term by term.

\subsection*{AI usage disclosure} Generative AI tools were used in this project for for literature review, exposition, and proofreading. The author takes
full responsibility for all content.

\subsection*{Acknowledgements} This project was supported by DECRA Grant DE220100918 from the Australian Research Council. 

%%%%%%%%%%%%%%%%
\section{The Euclidean distance degree and the attention boundary}\label{sec:ED}

\subsection{The Euclidean distance degree}

Let $X\subset\rr^n$ be a real algebraic hypersurface and let $u\in\rr^n$ be a data point. The distance from $u$ to $X$ is attained at a point $x\in X$ where the vector $u-x$ is perpendicular to the tangent space $T_xX$. Such points are the critical points of the squared distance function
\[
d_u(x)=(x-u)\cdot(x-u)
\]
restricted to $X$. To count them algebraically, we pass to the complex numbers. We extend the dot product to $\cc^n$ bilinearly, so that $d_u$ is still a polynomial and the critical equations are algebraic. The Hermitian extension $\sum_i|x_i-u_i|^2$ would not be holomorphic. Throughout, a variety given by displayed equations is taken with those equations: smoothness is tested by the Jacobian criterion applied to them, and intersection multiplicities are computed from them. Euler characteristics and numbers of points refer to the underlying set of complex points. For $V(f)$ this set can be larger than the Zariski closure of the real zeros.

\begin{definition}\label{def:ED}
Let $X=V(f)\subset\cc^n$ be a hypersurface with $\nabla f(x)\neq0$ for every $x\in X$, so that $X$ is smooth. A point $x\in X$ is an \emph{ED critical point} for the data $u\in\cc^n$ if there is $\lambda\in\cc$ with
\begin{equation}\label{eq:Lagrange}
f(x)=0\quad\text{and}\quad x-u=\lambda\,\nabla f(x).
\end{equation}
For general $u$ the number of ED critical points is finite and independent of $u$. This number is the \emph{Euclidean distance degree} $\EDdeg(X)$ of $X$ \cite{DHOST16}.
\end{definition}

The system \eqref{eq:Lagrange} is the Lagrange multiplier formulation of ``$u-x$ is normal to $X$ at $x$''. Since $\nabla f(x)\neq0$, the multiplier $\lambda$ is determined by $x$. Every real critical point is a complex critical point, so $\EDdeg(X)$ bounds the number of real critical points for every general real $u$. The nearest point is among the real critical points. A method that solves the system \eqref{eq:Lagrange} over $\cc$ computes all complex critical points and discards the non-real ones, so $\EDdeg(X)$ is the number of solutions that such a method computes.

\begin{example}\label{ex:EDconics}
\leavevmode
\begin{enumerate}
\item A line in $\cc^2$ whose direction is not isotropic has ED degree $1$: there is one foot of the perpendicular.
\item The complex circle $x_1^2+x_2^2=r^2$ has ED degree $2$: from a general point there is a nearest and a farthest point.
\item The parabola $x_2=x_1^2$ has ED degree $3$: from a point inside the parabola one can draw three normals to it.
\end{enumerate}
\end{example}

Example~\ref{ex:EDconics}(2) already shows that the ED degree depends on the metric, not only on the shape of $X$. An ellipse that is not a circle has ED degree $4$. The circle is special because it passes through the two \emph{circular points at infinity} (Example~\ref{ex:conicsinfinity}), and so does every circle. Two conics meet in four points of $\pp^2$, but for two circles two of the four are always the circular points, whatever the centres and radii. Intersections that are forced at infinity in this way do not give critical points, and they lower the ED degree (Example~\ref{ex:MRWchecks}). In $n$ variables the two circular points are replaced by a quadric at infinity, the isotropic quadric $\Omega$ of Section~\ref{subsec:absolute}, and this paper measures how the closure of the attention boundary meets $\Omega$.

\subsection{Known results and methods}\label{subsec:known}

The systematic study of the ED degree was begun by Draisma, Horobe\c{t}, Ottaviani, Sturmfels and Thomas \cite{DHOST16}, see also the textbook \cite{BKS24}. We recall the results and methods relevant to this paper.

\emph{General hypersurfaces.} A general hypersurface of degree $e$ in $\cc^n$ has
\begin{equation}\label{eq:DHOST}
\EDdeg=e\sum_{i=0}^{n-1}(e-1)^i,
\end{equation}
\cite{DHOST16}. For cubics this is $3(2^n-1)$, which equals $9$, $21$, $45$, $93$ and $189$ for $n=2,3,4,5,6$. It is the case of equality in the general upper bound \cite[Proposition~2.6]{DHOST16}, which is proved there by a Chern class computation for the projective closure. For a hypersurface that is not general, some of the solutions can lie at infinity, and then the ED degree is smaller. We recover \eqref{eq:DHOST} by our method in Proposition~\ref{prop:generalcubic}.

\emph{Chern classes and Euler characteristics.} For a smooth projective variety in general position with respect to the \emph{isotropic quadric} $V(x_1^2+\dots+x_n^2)\subset\pp^{n-1}$, the ED degree is a combination of its polar degrees, or equivalently of its Chern classes \cite{DHOST16, AH18}. Maxim, Rodriguez and Wang expressed the ED degree as a signed Euler characteristic of an open subvariety, for projective varieties \cite{MRW20c} and for affine varieties \cite{MRW20a}. The affine version (Theorem~\ref{thm:MRW} below) is the starting point of this paper. When a projective variety is not in general position with respect to the isotropic quadric, its ED degree can be smaller than the general value, and \cite{MRW20b} computes this \emph{defect} from the singularities of a certain intersection.

\emph{Polyhedral methods.} When the critical equations are sparse, that is, when only a few of the monomials of their degree occur in them, the number of their isolated solutions with all coordinates nonzero, counted with multiplicity, is at most a mixed volume of Newton polytopes, with equality for general coefficients, by Bernstein's theorem \cite{B75}. Breiding, Sottile and Woodcock developed this approach for ED degrees \cite{BSW22}, and Thang and Thuy extended it to complete intersections \cite{TT24}.

\emph{Neural networks.} In \cite{ADM26a} the ED degree of the decision boundary of a polynomial neural network is proposed as a measure of the complexity of exact robustness verification. A method that finds all complex solutions of the critical equations, for instance by homotopy continuation, must compute one solution for each complex critical point. The ED degrees are computed there numerically, by monodromy, for several architectures, including lightning self-attention \cite{ADM26a, ADM26c}. Different ED-degree questions for neural networks, concerning the variety of functions a network can represent rather than a decision boundary, are studied in \cite{G25, G26}.

The ED degree counts complex critical points for general data. A smaller ED degree does not by itself imply a larger robustness radius or a faster verifier, but it is the number of solutions that a method enumerating all complex critical points must return.

\subsection{Lightning self-attention and its decision boundary}\label{subsec:attention}

The input of a self-attention layer is a sequence of $t$ vectors $x_1,\dots,x_t\in\rr^d$, the \emph{tokens}, for example, each token may encode a word of a sentence. The number $d$ is the \emph{embedding dimension}. We collect the tokens as the columns of a matrix $x\in\rr^{d\times t}$. The layer has three weight matrices: the \emph{query} matrix $W_Q$, the \emph{key} matrix $W_K$ and the \emph{value} matrix $W_V$. For each pair of tokens it computes the scalar $x_j^{\mathsf T}Ax_i$, where $A=W_K^{\mathsf T}W_Q$ is the \emph{attention matrix}. This scalar is the \emph{attention weight}, it measures how much token $i$ takes from token $j$. The $i$-th output of the layer is the weighted sum $\sum_j(x_j^{\mathsf T}Ax_i)\,W_Vx_j$. In matrix form the layer is
\[
\varphi_W(x)=W_V\,x\,\big(x^{\mathsf T}Ax\big),
\]
which is cubic in the entries of $x$ \cite{HMK25}.

In ordinary self-attention the attention weights are first normalised by the \emph{softmax} map $z\mapsto\big(e^{z_j}/\sum_ke^{z_k}\big)_j$, which for each $i$ turns the vector of weights $(x_j^{\mathsf T}Ax_i)_j$ into a probability vector. The softmax is not a polynomial, so the layer is then no longer algebraic. \emph{Lightning} self-attention omits the softmax \cite{HMK25, ADM26b}, and it is the layer studied here.

A binary classifier applies an affine map, the \emph{readout}, to the output of the layer to obtain two scores $f_1,f_2$, and assigns $x$ to the class with the larger score. Its \emph{decision boundary} is $\{x:f_1(x)=f_2(x)\}$ \cite[\S5.1]{ADM26a}, a hypersurface in $\rr^{dt}$. As in Section~\ref{sec:ED} we extend scalars and consider it in $\cc^{d\times t}=\cc^{dt}$.

\begin{lemma}[Euler's identity]\label{lem:scaling}
Let $p\in\cc[x_1,\dots,x_n]$ be a form of degree $e$, that is, a homogeneous polynomial of degree $e$. Then $p(\lambda x)=\lambda^ep(x)$ for all $\lambda\in\cc$ and $x\in\cc^n$, and
\[
x\cdot\nabla p(x)=e\,p(x).
\]
\end{lemma}

\begin{proof}
The first statement holds for each monomial of degree $e$. Differentiating it with respect to $\lambda$ at $\lambda=1$ gives the second.
\end{proof}

\begin{proposition}[{\cite[\S2]{HMK25}, \cite[\S2.1]{ADM26b}}]\label{prop:homogeneous}
The decision boundary of a lightning self-attention binary classifier is $X=V(f)$ with
\[
f=b+g,
\]
where $b\in\cc$ is a constant and $g$ is a cubic form in the $n=dt$ entries of $x$.
\end{proposition}

\begin{proof}
Each entry of $\varphi_W(x)=W_V\,x\,(x^{\mathsf T}Ax)$ is a sum of products of three entries of $x$, hence a cubic form. The readout is affine, so $f_1-f_2=b+g$, where $g$ is a linear combination of the entries of $\varphi_W(x)$ and $b$ is a constant.
\end{proof}

The reason is structural: there are no bias terms inside the attention layer. Each of the three factors $x$, $x^{\mathsf T}$ and $x$ contributes exactly one degree, and the only constant enters through the readout. Biases in the query, key or value maps, residual connections, or normalisation layers would add terms of degree $0$, $1$ or $2$ to $g$, and the results of this paper would not apply directly. Homogeneity is used throughout: in the smoothness of $X$ (Lemma~\ref{lem:smooth}), in the shape of its projective closure (Section~\ref{subsec:closure}), in the cyclic covering (Proposition~\ref{prop:cyclic}), and in the local form of the singularities at infinity (Lemma~\ref{lem:A2}).

\begin{lemma}\label{lem:smooth}
Let $g$ be a cubic form and $b\neq0$. Then $X=V(b+g)\subset\cc^n$ is smooth.
\end{lemma}

\begin{proof}
Singular points of $X$ occur at points such that $b+g(x)=0$  and $\nabla g(x)=0$. Euler's identity gives $3g(x)=x\cdot\nabla g(x)=0$, which implies $0=b+g(x)=b$ providing a contradiction as $b\ne 0$.
\end{proof}

If $b=0$ the boundary is the cone $V(g)$, which is singular at the origin. We always assume $b\neq0$.

\emph{The scalar rank-one model.} We study the case where the value map has a single output, $W_V=v^{\mathsf T}$ with $v\in\cc^d$, and the attention matrix has rank one, $A=kq^{\mathsf T}$ with $k,q\in\cc^d$. Then $\varphi_W(x)\in\cc^{1\times t}$, and the readout difference is $\varphi_W(x)w+b$ for some $w\in\cc^t$ and $b\in\cc$. Since
\[
v^{\mathsf T}xx^{\mathsf T}k=\sum_{r=1}^t(v^{\mathsf T}x_r)(k^{\mathsf T}x_r)=\sum_{r=1}^tx_r^{\mathsf T}Sx_r=\tr(x^{\mathsf T}Sx),
\]
where $S=\sym(vk^{\mathsf T})=\tfrac12(vk^{\mathsf T}+kv^{\mathsf T})$, the decision boundary is $X_{t,d}=V(f)$ with
\begin{equation}\label{eq:boundary}
f(x)=b+\ell(x)\,h(x),\quad\text{where}\quad \ell(x)=q^{\mathsf T}xw\quad\text{and}\quad h(x)=\tr(x^{\mathsf T}Sx).
\end{equation}
Here $g=\ell h$ with $\ell$ linear and $h$ quadratic. For the analogous description of single-token cubics, in which the quadratic factor has bounded rank, see \cite{ADM26b}. As $v$ and $k$ vary over $\cc^d$, the image of the map $(v,k)\mapsto\sym(vk^{\mathsf T})$ is the locus of symmetric matrices $S$ satisfying $\operatorname{rank}S\leq 2$ (see also \cite[Lemma~D.9]{RAS26}). Indeed, the image of $\sym(vk^{\mathsf T})$ is contained in $\Span(v,k)$ and
\[
z^{\mathsf T}\sym(vk^{\mathsf T})z=(v\cdot z)(k\cdot z).
\]
Conversely, suppose that $S$ is symmetric of rank at most two. The induced bilinear form on $\cc^d/\ker S$ is nondegenerate, so by Theorem~\ref{thm:diag} there are linear forms $L_1,L_2$ on $\cc^d$, either of which may vanish, such that
\[
z^{\mathsf T}Sz=L_1(z)^2+L_2(z)^2
=(L_1(z)+iL_2(z))(L_1(z)-iL_2(z)).
\]
Taking $v$ and $k$ to be the coefficient vectors of these two linear factors gives $S=\sym(vk^{\mathsf T})$.

The metric is the Frobenius inner product $\tr(x^{\mathsf T}y)$, which is the standard dot product in the entries of $x$. In operator language, let $\mathcal S$ denote the self-adjoint operator $x\mapsto Sx$ on $\cc^{d\times t}$, and let $\hat q=qw^{\mathsf T}$. Then
\begin{equation}\label{eq:operatorform}
h(x)=\langle\mathcal Sx,x\rangle\quad\text{and}\quad\ell(x)=\langle\hat q,x\rangle.
\end{equation}
The eigenspaces of $\mathcal S$ are $E\otimes\cc^t$ for the eigenspaces $E$ of $S$, so each eigenvalue of $S$ has its multiplicity multiplied by $t$. For general $v,k$ and $d\ge2$, $S$ has two distinct nonzero eigenvalues $s_1,s_2$ with nonisotropic eigenvectors, and for $d\ge3$ a kernel of dimension $d-2$.

We write $\EDdeg(t,d)$ for the ED degree of $X_{t,d}$ for general weights $(v,k,q,w,b)$.

\begin{theorem}\label{thm:main}
For general weights, the ED degree of the scalar rank-one lightning self-attention decision boundary is given below.
\\
\begin{center}
\begin{tabular}{c|ccc}
 & $d=1$ & $d=2$ & $d\ge3$\\\hline
$t=1$ & $3$ & $9$ & $12$\\
$t\ge2$ & $7$ & $17$ & $20$
\end{tabular}
\end{center}
\end{theorem}

The proof of Theorem~\ref{thm:main} is completed in Section~\ref{sec:computations}. A reader who wishes to see first why only six cases occur can go from here directly to Section~\ref{sec:reduction}: Lemma~\ref{lem:confinement} confines the critical points to a small subspace, Theorem~\ref{thm:stabilization} replaces it by a fixed one, and Theorem~\ref{thm:basecases} with the table in Section~\ref{subsec:normalforms} lists the six resulting hypersurfaces. That section uses little from Sections~\ref{sec:proj}--\ref{sec:master}, which are needed for the computation of the six ED degrees in Section~\ref{sec:computations}.

%%%%%%%%%%%%%%%%
\section{Affine and projective geometry}\label{sec:proj}

This section collects the projective geometry used in the paper. We illustrate each notion on a running example, the plane cubic $V(b+\ell_1\ell_2\ell_3)\subset\cc^2$ with three pairwise nonproportional linear forms $\ell_i$. When the forms $\ell_i$ are general this is the case $(t,d)=(1,2)$, and when two of them are isotropic it is the case $(t,d)=(2,1)$ (Section~\ref{subsec:normalforms}).

\subsection{Projective space and points at infinity}

Projective space $\pp^n$ is the set of lines through the origin in $\cc^{n+1}$. A point is written $[X_0:X_1:\dots:X_n]$, where the $X_i$ are not all zero and $[X]=[\lambda X]$ for $\lambda\neq0$. The open set $U_0=\{X_0\neq0\}$ is identified with affine space $\af^n=\cc^n$ by
\[
[X_0:X_1:\dots:X_n]\longmapsto x=\Big(\frac{X_1}{X_0},\dots,\frac{X_n}{X_0}\Big),\quad\text{with inverse}\quad x\longmapsto[1:x_1:\dots:x_n].
\]
Its complement $\Hinf=\{X_0=0\}$ is a copy of $\pp^{n-1}$ with homogeneous coordinates $[X_1:\dots:X_n]$, the \emph{hyperplane at infinity}.

Points at infinity are directions. If $v\in\cc^n$ is nonzero, then along the line $x=sv$,
\[
[1:sv]=[s^{-1}:v]\longrightarrow[0:v]\quad\text{as }s\to\infty.
\]
So all lines with direction $v$ meet $\Hinf$ at the same point $[0:v]$, and $\Hinf$ is the space of directions in $\cc^n$.

Let $f\in\cc[x_1,\dots,x_n]$ have degree $e$, and let $f_e$ be its part of top degree. The \emph{homogenisation} of $f$ is the form
\[
F(X_0,\dots,X_n)=X_0^e\,f\Big(\frac{X_1}{X_0},\dots,\frac{X_n}{X_0}\Big),
\]
and $f(x)=F(1,x)$ recovers $f$. Though elementary, we present the next result as a lemma as it will be cited later.

\begin{lemma}\label{lem:closure}
The closure of $V(f)\subset\af^n$ in $\pp^n$ is $V(F)$. Its points at infinity form $V(F)\cap\Hinf=V(f_e)\subset\pp^{n-1}$.
\end{lemma}

\begin{proof}
We have $V(F)\cap U_0=V(f)$ and $F(0,X_1,\dots,X_n)=f_e$. Since $f_e\neq0$, the hyperplane $\Hinf$ is not a component of $V(F)$, hence $V(f)$ is dense in $V(F)$.
\end{proof}

The points of $V(f_e)$ are the \emph{asymptotic directions} of $V(f)$. For a closed subvariety $Z\subset\pp^n$ we write
\[
\partial Z=Z\cap\Hinf
\]
and call it the \emph{part of $Z$ at infinity}. If no irreducible component of $Z$ is contained in $\Hinf$, then $Z$ is the closure of its affine part $Z\setminus\partial Z$. The language here is unfortunate for algebraic geometers as the affine varieties $V(f)$ are known as the decision \emph{boundary}. So Lemma~\ref{lem:closure} says that $\partial V(F)=V(f_e)$.

\begin{example}\label{ex:conicsinfinity}
Let $[X_0:X_1:X_2]$ be homogeneous coordinates on $\pp^2$.
\begin{enumerate}
\item The hyperbola $x_1x_2=1$ meets the line at infinity in $[0:1:0]$ and $[0:0:1]$, the directions of its two asymptotes.
\item The parabola $x_2=x_1^2$ meets the line at infinity only in $[0:0:1]$, the direction of its axis, and is tangent to it there.
\item The circle $(x_1-\beta_1)^2+(x_2-\beta_2)^2=r^2$ meets the line at infinity where $X_1^2+X_2^2=0$, that is, in the \emph{circular points} $[0:1:i]$ and $[0:1:-i]$. These do not depend on $\beta$ or $r$. Hence every circle passes through the circular points. Conversely, a smooth conic through the two circular points is the closure of a circle (Lemma~\ref{lem:spheres}). So a circle may be defined as a smooth conic through the two circular points, and we use the word circle also for the closure.
\end{enumerate}
\end{example}

\subsection{The closure of $V(b+g)$}\label{subsec:closure}

Let $g$ be a form of degree $e\ge2$ in $n$ variables and $b\neq0$. In this paper $e=3$, except in Section~\ref{subsec:generalcubic}. The homogenisation of $f=b+g$ is
\begin{equation}\label{eq:F}
F=bX_0^e+G(X_1,\dots,X_n),
\end{equation}
where $G$ denotes $g$ regarded as a form on $\Hinf=\pp^{n-1}$. So $\Xbar=V(F)$ and its part at infinity is $\partial\Xbar=V(G)$. For $e=3$ we call $\partial\Xbar$ the \emph{cubic at infinity}. Because $g$ is homogeneous, $F$ has no terms mixing $X_0$ with $X_1,\dots,X_n$. This has two consequences.

Consider a point $p=[0:v]\in\Hinf$ and an index $k$ with $v_k\neq0$. On the chart $U_k=\{X_k\neq0\}$, the function $z=X_0/X_k$ is a local equation of $\Hinf$, and
\begin{equation}\label{eq:localinfinity}
\frac{F}{X_k^e}=b\,z^e+\widetilde G,\quad\text{where}\quad \widetilde G=G\Big(\frac{X_1}{X_k},\dots,1,\dots,\frac{X_n}{X_k}\Big)
\end{equation}
does not involve $z$. Near infinity, $\Xbar$ is therefore the set $z^e=-\widetilde G/b$.

Now the projection from the origin exhibits $\Xbar$ as a cyclic cover.

\begin{proposition}\label{prop:cyclic}
The origin $[1:0:\dots:0]$ does not lie on $\Xbar$, and the projection
\[
\pi\colon\Xbar\to\pp^{n-1},\quad[X_0:X_1:\dots:X_n]\mapsto[X_1:\dots:X_n]
\]
is a finite map of degree $e$ with branch locus $V(G)$. Over $\pp^{n-1}\setminus V(G)$ it is an unramified covering with $e$ sheets, and over $V(G)$ it is totally ramified. On $X$ the map is $x\mapsto[x]=[x_1:\dots:x_n]$.
\end{proposition}

\begin{proof}
We have $F(1,0,\dots,0)=b\neq0$, so $\pi$ is defined on $\Xbar$. The fibre over $[v]$ is $\{[\lambda:v]:b\lambda^e+G(v)=0\}$. It is the single point $[0:v]$ if $G(v)=0$, and $e$ distinct points with $\lambda\neq0$ if $G(v)\neq0$. Hence the preimage of $\pp^{n-1}\setminus V(G)$ is $\Xbar\setminus\Hinf=X$. On the open set $\{v_k=1,\ G(v)\neq0\}$ the preimage is $\{(v,\lambda):\lambda^e=-G(v)/b\}$, the pullback of the covering $\lambda\mapsto\lambda^e$ of $\cc^*$. Hence $\pi$ is an unramified covering there.
\end{proof}

So $\Xbar$ is the cyclic cover of degree $e$ of $\pp^{n-1}$ branched along $V(G)$, and the affine hypersurface $X$ is the part of $\Xbar$ over which $\pi$ is unramified. The hypersurface $X=\{g=-b\}$ is the \emph{global Milnor fibre} of the form $g$, and Proposition~\ref{prop:cyclic} is the classical description of the Milnor fibre of a form of degree $e$ as a cyclic cover with $e$ sheets of the complement of its projective hypersurface \cite{M68, D92}.

\begin{lemma}\label{lem:singXbar}
$\Sing\Xbar=\{[0:v]:\nabla G(v)=0\}$. We denote this set by $\Sigma_G=\Sing V(G)\subset\Hinf$.
\end{lemma}

\begin{proof}
$\partial F/\partial X_0=e\,bX_0^{e-1}$ vanishes only on $\Hinf$, and there the other partial derivatives are the entries of $\nabla G$.
\end{proof}

\begin{example}\label{ex:guide1}
For the running example $g=\ell_1\ell_2\ell_3$ with $n=2$, the cubic at infinity is three distinct points of $\pp^1$, so $\Sigma_G=\emptyset$ and $\Xbar$ is a smooth plane cubic, that is, an elliptic curve. The projection $\pi$ exhibits it as a triple cover of $\pp^1$ with three branch points, over each of which it is totally ramified. Hence the Riemann-Hurwitz theorem provides an alternate path to show $\Xbar$ is an elliptic curve.
\end{example}

\subsection{Bilinear forms and isotropic vectors}\label{subsec:metric}

The ED degree depends on a choice of metric, which over $\cc$ is a nondegenerate symmetric bilinear form $B(x,y)=x^{\mathsf T}My$, where $M$ is symmetric and invertible. In the attention problem it is the Frobenius form, which is already the standard form $x\cdot y$ in the entries of $x$. In some arguments, however, it is convenient to choose coordinates adapted to $g$ and allow a general metric, or conversely. The following classical fact shows that nothing is lost when we do this.

\begin{theorem}\label{thm:diag}
Let $B(x,y)=x^{\mathsf T}My$ be a nondegenerate symmetric bilinear form on $\cc^n$. Then there is a basis $e_1,\dots,e_n$ of $\cc^n$ with $B(e_i,e_j)=\delta_{ij}$. Equivalently, there is $P\in\GL_n(\cc)$ with $P^{\mathsf T}MP=I$. If $B$ is real and positive definite, $P$ can be taken real.
\end{theorem}

\begin{proof}
This is the Gram--Schmidt process, with one change: a vector $v$ with $B(v,v)\neq0$ must be chosen at each step. One exists, since otherwise $2B(v,w)=B(v+w,v+w)-B(v,v)-B(w,w)$ vanishes identically. Set $e_1=v/\sqrt{B(v,v)}$ and continue in $e_1^\perp$, on which $B$ is nondegenerate.
\end{proof}

\begin{proposition}\label{prop:EDinvariant}
Let $P^{\mathsf T}MP=I$. The map $x\mapsto P^{-1}x$ identifies the ED critical points of $X$ with respect to $B$ and data $u$ with the ED critical points of $P^{-1}X$ with respect to the standard form and data $P^{-1}u$. In particular $\EDdeg_B(X)=\EDdeg(P^{-1}X)$. If $X=V(b+g)$ with $g$ a form of degree $e$, then $P^{-1}X=V(b+g\circ P)$ with $g\circ P$ a form of degree $e$.
\end{proposition}

\begin{proof}
With $x=Py$ and $u=Pu'$ we have $(x-u)^{\mathsf T}M(x-u)=(y-u')\cdot(y-u')$, so critical points correspond. Since $P$ is invertible, $u$ is general exactly when $u'$ is. The last statement holds because $P$ is linear.
\end{proof}

The same computation shows that the ED degree is invariant under translations and under the complex orthogonal group $O_n(\cc)=\{P:P^{\mathsf T}P=I\}$, and that it is unchanged when $X$ is scaled. Over $\cc$ only the nondegeneracy of the metric matters, not its signature. The signature affects which critical points are real, which the ED degree does not see.

Over $\cc$ the standard form has nonzero \emph{isotropic} vectors, those with $x\cdot x=0$, for example $(1,i)$ in $\cc^2$. A subspace is \emph{nondegenerate} if the restriction of the form to it is nondegenerate. For example, a line $\cc v$ is nondegenerate exactly when $v$ is not isotropic.

\subsection{The isotropic quadric and spheres}\label{subsec:absolute}

Write
\[
N(X)=X_1^2+\dots+X_n^2
\]
for the form on $\Hinf$ corresponding to $x\cdot x$.

\begin{definition}
The \emph{isotropic quadric} is $\Omega=V(X_0,N)\subset\Hinf=\pp^{n-1}$ \cite{DHOST16}. It is the set of isotropic directions, a smooth quadric of dimension $n-2$. For $n=2$ it consists of the two circular points, and for $n=3$ it is a conic. Classically it is called the absolute quadric.
\end{definition}

For $\beta\in\cc^n$ and $\beta_0\in\cc$, the \emph{sphere} with centre $\beta$ is
\[
Q_\beta=V\big((x-\beta)\cdot(x-\beta)+\beta_0\big)\subset\af^n.
\]
Expanding, $(x-\beta)\cdot(x-\beta)+\beta_0=x\cdot x-2\beta\cdot x+\gamma$ with $\gamma=\beta\cdot\beta+\beta_0$, so its closure is the quadric
\[
\Qbar=V(N_\beta)\subset\pp^n,\quad\text{where}\quad N_\beta=N(X)-2X_0\,\beta\cdot X+\gamma X_0^2\quad\text{and}\quad\beta\cdot X=\sum_{i=1}^n\beta_iX_i.
\]

\begin{lemma}\label{lem:spheres}
\leavevmode
\begin{enumerate}
\item For every $\beta$, $\partial\Qbar=\Qbar\cap\Hinf=\Omega$. That is, every sphere passes through the isotropic quadric.
\item The determinant of the symmetric matrix of $\Qbar$ is $\beta_0$, so $\Qbar$ is smooth if and only if $\beta_0\neq0$.
\item The closures of spheres, together with their degenerations, form the linear system of quadrics spanned by $N$, $X_0X_1,\dots,X_0X_n$ and $X_0^2$. Its base locus is exactly $\Omega$.
\end{enumerate}
\end{lemma}

\begin{proof}
For (1), set $X_0=0$. For (2), in the variables $(X_0,X_1,\dots,X_n)$ the matrix of $\Qbar$ is
\[
\begin{pmatrix}\gamma&-\beta^{\mathsf T}\\-\beta&I_n\end{pmatrix},
\]
whose determinant is $\gamma-\beta\cdot\beta=\beta_0$ by the Schur complement formula, and a quadric is smooth exactly when its matrix is invertible. For (3), the common zeros of $X_0^2,X_0X_1,\dots,X_0X_n$ form $\Hinf$, and on $\Hinf$ the remaining generator is $N$.
\end{proof}

Part~(3) is the key to the paper. By Bertini's theorem (Theorem~\ref{thm:Bertini}), a general sphere meets $X$ transversely everywhere away from the base locus $\Omega$, which lies at infinity. So the special behaviour of the ED problem for $X$ is concentrated on $V(G)\cap\Omega$.

\begin{example}\label{ex:guide2}
In the running example, $V(G)$ consists of the three points $\ell_i=0$ of $\pp^1$, and $\Omega$ consists of the two circular points. If no $\ell_i$ vanishes at a circular point, then $V(G)\cap\Omega=\emptyset$. A line $\ell_i=a_i\cdot x=0$ has direction $(a_{i2},-a_{i1})$, which is isotropic exactly when $a_i\cdot a_i=0$. So $V(G)\cap\Omega=\emptyset$ when the three forms $\ell_i$ are nonisotropic.
\end{example}

\subsection{Smoothness, transversality and Bertini's theorem}\label{subsec:transversality}

Let $Y=V(F_1,\dots,F_k)\subset\pp^n$ have codimension $k$. The \emph{Jacobian criterion} says that $Y$ is smooth of dimension $n-k$ at $p$ if and only if the gradients $\nabla F_1(p),\dots,\nabla F_k(p)$ are linearly independent. For the intersection $Y=\Xbar\cap\Qbar$ of two hypersurfaces, a point $p\in Y$ is singular exactly when $\nabla F(p)$ and $\nabla N_\beta(p)$ are proportional, including the case $\nabla F(p)=0$. Geometrically, either $\Xbar$ is singular at $p$, or $\Xbar$ and $\Qbar$ have the same tangent hyperplane at $p$.

Let $A$ and $B$ be subvarieties of a variety $Z$, and let $p\in A\cap B$ be a point at which $A$, $B$ and $Z$ are smooth. Then $A$ and $B$ \emph{intersect transversely} at $p$ if $T_pA+T_pB=T_pZ$. In this case $A\cap B$ is smooth at $p$ of dimension $\dim A+\dim B-\dim Z$. Two hypersurfaces intersect transversely at $p$ if and only if their tangent hyperplanes at $p$ are distinct, otherwise they are \emph{tangent} at $p$.

\begin{theorem}[Bertini, {\cite[III.10.9]{H77}}, {\cite[p.~137]{GH78}}]\label{thm:Bertini}
Let $Z$ be a smooth quasi-projective variety over $\cc$ and let $\mathcal L$ be a finite-dimensional linear system of divisors on $Z$. Then a general member of $\mathcal L$ is smooth away from the base locus of $\mathcal L$.
\end{theorem}

\begin{example}[Circles and a curve through a circular point]\label{ex:circlesBertini}
By Lemma~\ref{lem:spheres}(3) with $n=2$, the closures of the circles in the plane are members of the linear system of conics
\[
a\,(X_1^2+X_2^2)+X_0\,(b_1X_1+b_2X_2)+c\,X_0^2=0,
\]
which is spanned by the four conics $N=X_1^2+X_2^2$, $X_0X_1$, $X_0X_2$ and $X_0^2$. A member with $a\neq0$ is the closure of a circle with centre $-(b_1,b_2)/2a$. A member with $a=0$ is the union of the line at infinity and another line. The base locus consists of the two circular points $I=[0:1:i]$ and $J=[0:1:-i]$. Let $C\subset\pp^2$ be a curve.
\begin{enumerate}
\item \emph{Away from $I$ and $J$.} By Bertini's theorem, applied on the smooth locus of $C$, a general circle meets $C$ transversely at every smooth point of $C$ other than $I$ and $J$.
\item \emph{At a smooth point of $C$ on the base locus.} Suppose that $I\in C$ and that $C$ is smooth at $I$ with tangent line $T\neq\Hinf$. The closure of the circle with centre $\beta$ is $V(N_\beta)$, and
\[
\nabla N_\beta=\big(-2\beta\cdot X+2\gamma X_0,\ 2X_1-2\beta_1X_0,\ 2X_2-2\beta_2X_0\big).
\]
At $I=[0:1:i]$ this is $\big(-2(\beta_1+i\beta_2),\,2,\,2i\big)$. So the tangent line to the circle at $I$ is
\[
-(\beta_1+i\beta_2)X_0+X_1+iX_2=0.
\]
It contains $I$, since $1+i\cdot i=0$, and it contains the centre $[1:\beta_1:\beta_2]$, since $-(\beta_1+i\beta_2)+\beta_1+i\beta_2=0$. Hence the tangent line at $I$ to a circle is the line joining $I$ to its centre, and the circle is tangent to $C$ at $I$ if and only if its centre lies on $T$. This is one linear condition on $\beta$. So a general circle is transverse to $C$ at $I$, but the circles whose centres lie on $T$ are not.
\item \emph{At a singular point of $C$ on the base locus.} Suppose that $C$ has a node at $I$. Then every circle meets $C$ at $I$ with multiplicity at least two, and no choice of centre helps.
\end{enumerate}
The isotropic quadric plays the role of $\{I,J\}$ in higher dimension, and cases (2) and (3) are the two kinds of point that occur on it in Lemma~\ref{lem:singY}.
\end{example}

Finally, we record when a hypersurface is tangent to the isotropic quadric. At a point $[x]\in\Omega$ the tangent hyperplane to $\Omega$ in $\pp^{n-1}$ is $x^\perp=\{y:x\cdot y=0\}$, since $\nabla N=2x$. At a smooth point $[x]$ of $V(G)$ the tangent hyperplane is $\nabla G(x)^\perp$. Hence $V(G)$ and $\Omega$ are tangent at a common smooth point $[x]$ if and only if $\nabla G(x)=\mu x$ for some $\mu\neq0$.

\begin{definition}\label{def:eigen}
We call a point $[x]\in\pp^{n-1}$ with $x\cdot x=0$ and $\nabla G(x)=\mu x$ for some $\mu\neq0$ an \emph{isotropic eigenpoint} of the form $G$, and we write
\[
E_G=\big\{[x]\in\pp^{n-1}:\ x\cdot x=0,\ \nabla G(x)=\mu x\text{ for some }\mu\neq0\big\}
\]
for the set of isotropic eigenpoints. Every $[x]\in E_G$ lies on $V(G)$, because $e\,G(x)=x\cdot\nabla G(x)=\mu\,x\cdot x=0$ by Euler's identity, where $e$ is the degree of $G$. So $E_G$ consists of the points of $V(G)\cap\Omega$ at which $V(G)$ is smooth and tangent to $\Omega$.
\end{definition}

The name comes from the spectral theory of tensors \cite{L05, Q05}. A cubic form $G$ corresponds to a symmetric tensor $T$ of order three, and $x$ is called an \emph{eigenvector} of $T$ if $\nabla G(x)$ is a multiple of $x$. For a quadratic form $x^{\mathsf T}Ax$ with $A$ symmetric this is the usual notion, since $\nabla(x^{\mathsf T}Ax)=2Ax$. A general cubic form in $n$ variables has $2^n-1$ eigenvectors up to scaling \cite{CS13}. Eigenvectors are usually normalised by $x\cdot x=1$. This is not possible for the isotropic ones. They are the points of $E_G$, where the eigenvalue is nonzero, and the singular points of $V(G)$ on $\Omega$, where $\nabla G(x)=0$.

%%%%%%%%%%%%%%%%
\section{Euler characteristics and singularities}\label{sec:topology}

\subsection{The Euler characteristic}

For a topological space $T$ with finite-dimensional rational cohomology, for example a finite CW complex or a complex algebraic variety, the \emph{Euler characteristic} is
\[
\chi(T)=\sum_k(-1)^k\dim_{\qq}H^k(T;\qq).
\]
For a finite cell complex this is the alternating count of cells, $\chi(T)=\sum_k(-1)^k\#\{k\text{-cells}\}$, which recovers Euler's formula $V-E+F=2$ for the sphere. We use the following properties for complex algebraic varieties with their classical topology, that is, the complex analytic topology and not the Zariski topology, see \cite[\S4.5]{F93} and \cite{D92}.

\begin{enumerate}
\item (Additivity) If $Z\subset T$ is a closed subvariety, then $\chi(T)=\chi(Z)+\chi(T\setminus Z)$.
\item (Multiplicativity) If $E\to B$ is a locally trivial fibration with fibre $F$, then $\chi(E)=\chi(F)\chi(B)$. In particular, an unramified covering of degree $k$ satisfies $\chi(E)=k\,\chi(B)$.
\item (Homotopy invariance) Homotopy equivalent spaces have the same Euler characteristic.
\end{enumerate}

Property (1) is special to complex varieties. For general spaces, additivity holds for the Euler characteristic with compact supports, by the long exact sequence of the pair $(T,Z)$. For complex algebraic varieties the two Euler characteristics agree \cite[\S4.5]{F93}. For real spaces (1) fails: if $T=[0,1]$ and $Z$ consists of its two endpoints, then $\chi(T)=1$ but $\chi(Z)+\chi(T\setminus Z)=2+1$.

\begin{example}\label{ex:chi}
\leavevmode
\begin{enumerate}
\item A point has $\chi=1$, and $\cc^n$ is contractible, so $\chi(\cc^n)=1$.
\item $\cc^*=\cc\setminus\{0\}$ is homotopic to a circle, so $\chi(\cc^*)=0$, likewise $\chi((\cc^*)^k)=0$.
\item $\pp^1=\cc\sqcup\{\infty\}$ has $\chi=2$, and more generally $\pp^n=\cc^n\sqcup\cc^{n-1}\sqcup\dots\sqcup\cc^0$ has $\chi=n+1$.
\item $\pp^1$ minus $k$ points has $\chi=2-k$.
\item A compact Riemann surface of genus $g$ has $\chi=2-2g$. A smooth plane curve of degree $e$ has genus $(e-1)(e-2)/2$, so $\chi=-e(e-3)$: this is $2$ for a conic, $0$ for a cubic and $-4$ for a quartic.
\item A triangle of lines in $\pp^2$ has $\chi=3\cdot2-3=3$, so its complement has $\chi=0$, in agreement with $\pp^2\setminus\text{triangle}\cong(\cc^*)^2$.
\item A smooth quadric surface $\pp^1\times\pp^1$ has $\chi=4$, and a smooth cubic surface has $\chi=9$.
\end{enumerate}
\end{example}

\begin{example}\label{ex:guide3}
In the running example, $\Xbar$ is an elliptic curve (Example~\ref{ex:guide1}) and $X$ is $\Xbar$ minus three points, so $\chi(X)=0-3=-3$.
\end{example}

\subsection{The Maxim--Rodriguez--Wang formula}

\begin{theorem}[{\cite[Theorem~3.8]{MRW20a}}]\label{thm:MRW}
Let $X\subset\cc^n$ be smooth, closed and of pure dimension. For general $(\beta,\beta_0)\in\cc^n\times\cc$,
\[
\EDdeg(X)=(-1)^{\dim X}\chi(X\setminus Q_\beta).
\]
\end{theorem}

The theorem is a complex analogue of the Poincar\'e--Hopf theorem, which counts the zeros of a vector field by an Euler characteristic. The ED critical points are the zeros of the $1$-form $d(d_u)|_X$. Removing the sphere $Q_\beta$ from $X$ turns these counts into the Euler characteristic of a variety on which the logarithmic differential $dF/F$ of $F=(x-\beta)\cdot(x-\beta)+\beta_0$ is defined, in the spirit of Huh's theorem on maximum-likelihood degrees \cite{H13}. By Proposition~\ref{prop:EDinvariant}, Theorem~\ref{thm:MRW} holds for any fixed metric, with spheres taken in that metric.

\begin{example}\label{ex:MRWchecks}
\leavevmode
\begin{enumerate}
\item \emph{A line whose direction is not isotropic.} $X\cong\cc$, its point at infinity is not circular, and a general circle meets $X$ in two points, so $\chi(X\setminus Q_\beta)=1-2=-1$ and $\EDdeg=1$.
\item \emph{A circle.} $X$ is a conic minus its two circular points at infinity, so $X\cong\cc^*$ and $\chi(X)=0$. Two circles meet in four points of $\pp^2$ by B\'ezout's theorem, but two of these are the circular points (Example~\ref{ex:conicsinfinity}). So $X\cap Q_\beta$ is two points, $\chi(X\setminus Q_\beta)=-2$ and $\EDdeg=2$.
\item \emph{The parabola.} $X\cong\cc$, and its point at infinity $[0:0:1]$ is not circular, so all four B\'ezout points are affine. Thus $\chi(X\setminus Q_\beta)=1-4=-3$ and $\EDdeg=3$.
\end{enumerate}
\end{example}

The circle shows the mechanism behind this paper. The closure of every sphere contains $\Omega$, so it meets the closure of $X$ at every point at infinity of $X$ that lies on $\Omega$. These points are not in $X\cap Q_\beta$. For the circle, two of the four B\'ezout points are lost in this way, and the ED degree is $2$ instead of $4$. For $X=V(b+g)$ the points in question form $V(G)\cap\Omega$.

\begin{example}\label{ex:ninevsseven}
The same mechanism separates the two base cases in the plane, $(t,d)=(1,2)$ and $(t,d)=(2,1)$ (Sections~\ref{sec:reduction} and~\ref{sec:computations}). In both, $X=V(b+\ell_1\ell_2\ell_3)$ is the running example: $\Xbar$ is a smooth plane cubic with three points at infinity, so $\chi(X)=0-3=-3$, and Theorem~\ref{thm:MRW} gives $\EDdeg(X)=-\chi(X\setminus Q_\beta)=3+\#(X\cap Q_\beta)$. A general circle meets $\Xbar$ in six distinct points of $\pp^2$.
\begin{center}
\begin{tabular}{l|cccc}
 & $\#(\Xbar\cap\Qbar)$ & at infinity & $\#(X\cap Q_\beta)$ & $\EDdeg(X)$\\\hline
$(t,d)=(1,2)$ & $6$ & $0$ & $6$ & $9$\\
$(t,d)=(2,1)$ & $6$ & $2$ & $4$ & $7$
\end{tabular}
\end{center}
Both models have two input coordinates. In the second, $g=x_1(x_1^2+x_2^2)$ vanishes at both circular points, so every circle meets $\Xbar$ there, and only four intersections are affine. The points of $X\cap Q_\beta$ serve to compute an Euler characteristic. They are not themselves ED critical points.
\end{example}

\subsection{Chern classes and smooth complete intersections}\label{subsec:chern}

We require the Euler characteristic of a smooth complete intersection of a quadric and a cubic in $\pp^n$.
\begin{itemize}
\item The cohomology ring of $\pp^n$ is $H^*(\pp^n;\zz)=\zz[h]/(h^{n+1})$, where $h$ is the class of a hyperplane. If $Y\subset\pp^n$ has dimension $k$, then $\int_Yh^k=\deg Y$.
\item A complex vector bundle $E$ has a total Chern class $c(E)=1+c_1(E)+c_2(E)+\cdots$ with $c_i(E)\in H^{2i}$. The Chern class is multiplicative in short exact sequences, and $c(\OO(a))=1+ah$.
\item (Gauss--Bonnet--Chern) A compact complex manifold $Y$ of dimension $k$ has $\chi(Y)=\int_Yc_k(T_Y)$.
\item The Euler sequence $0\to\OO\to\OO(1)^{n+1}\to T_{\pp^n}\to0$ gives $c(T_{\pp^n})=(1+h)^{n+1}$. For a smooth complete intersection $Y$ of a quadric and a cubic, the normal bundle sequence $0\to T_Y\to T_{\pp^n}|_Y\to\OO(2)\oplus\OO(3)\to0$ gives $c(T_Y)=(1+h)^{n+1}(1+2h)^{-1}(1+3h)^{-1}$ restricted to $Y$.
\end{itemize}

For a power series $p(h)$, write $\coef{k}p(h)$ for the coefficient of $h^k$. We write $\chi_{2,3}(n)$ for the Euler characteristic of a smooth complete intersection $Y$ of a quadric and a cubic in $\pp^n$. Since $\dim Y=n-2$ and $\deg Y=6$, we obtain
\begin{equation}\label{eq:chism}
\chi_{2,3}(n)=6\,\coef{n-2}\frac{(1+h)^{n+1}}{(1+2h)(1+3h)}.
\end{equation}
This does not depend on the choice of $Y$. Indeed, the smooth complete intersections of type $(2,3)$ are parametrised by the complement of a discriminant hypersurface in a vector space, which is connected. By Ehresmann's theorem, a proper submersion is a locally trivial fibration, so all smooth members are diffeomorphic. Using $(1+2h)^{-1}(1+3h)^{-1}=1-5h+19h^2-65h^3+\cdots$, we find
\begin{center}
\begin{tabular}{c|ccccc}
$n$ & $1$ & $2$ & $3$ & $4$ & $5$\\\hline
$\coef{n-2}$ & $0$ & $1$ & $4-5$ & $10-25+19$ & $20-75+114-65$\\
$\chi_{2,3}(n)$ & $0$ & $6$ & $-6$ & $24$ & $-36$
\end{tabular}
\end{center}

These values have direct interpretations. For $n=1$ the intersection is empty. For $n=2$ it is six points, by B\'ezout's theorem. For $n=3$ it is a curve with canonical bundle $\OO(2+3-4)|_Y=\OO(1)|_Y$ by adjunction, so $2g-2=6$, $g=4$ and $\chi=-6$. For $n=4$ the canonical bundle is trivial and $H^1(Y,\OO_Y)=0$ by the Lefschetz hyperplane theorem, so $Y$ is a K3 surface, with $\chi=24$.

The same argument applies to other degrees. We write $\chi_e(n)$ for the Euler characteristic of a smooth hypersurface of degree $e$ in $\pp^n$, and $\chi_{2,e}(n)$ for that of a smooth complete intersection of a quadric and a hypersurface of degree $e$ in $\pp^n$. Then
\begin{equation}\label{eq:chie}
\chi_e(n)=e\,\coef{n-1}\frac{(1+h)^{n+1}}{1+eh}\quad\text{and}\quad\chi_{2,e}(n)=2e\,\coef{n-2}\frac{(1+h)^{n+1}}{(1+2h)(1+eh)}.
\end{equation}

\begin{example}\label{ex:chicheck}
We evaluate $\chi_e(n)$ in four cases.
\begin{enumerate}
\item A smooth conic: $2\,\coef1(1+h)^3(1+2h)^{-1}=2(3-2)=2$, in agreement with $\pp^1$.
\item A smooth plane cubic: $3\,\coef1(1+h)^3(1+3h)^{-1}=3(3-3)=0$, in agreement with a genus one curve.
\item A smooth quadric surface: $2\,\coef2(1+h)^4(1+2h)^{-1}=2(6-8+4)=4$, in agreement with $\pp^1\times\pp^1$.
\item A smooth cubic surface: $3\,\coef2(1+h)^4(1+3h)^{-1}=3(6-12+9)=9$.
\end{enumerate}
\end{example}

\subsection{Singularities of type $A_k$ and Milnor fibres}

Let $V=\{\phi=0\}$ be a hypersurface and $p\in V$ a singular point, so that $\nabla\phi(p)=0$. Inside a small ball $B$ around $p$ the hypersurface $V$ is a cone with vertex $p$, hence contractible. The nearby hypersurface $\{\phi=\varepsilon\}\cap B$, for small $\varepsilon\neq0$, is smooth, and at an isolated singular point it is not contractible (Theorem~\ref{thm:Milnor}). It is called the \emph{Milnor fibre} of $V$ at $p$. For example, at the node $y_1y_2=0$ of a plane curve, two discs meeting in a point, the Milnor fibre $y_1y_2=\varepsilon$ is a cylinder. The Milnor fibre measures how much topology is concentrated at the singular point.

A hypersurface $V$ has an \emph{$A_k$ singularity} at a point $p$ if there are local holomorphic coordinates $y_1,\dots,y_m$ centred at $p$ in which $V$ is given by
\[
y_1^{k+1}+y_2^2+\dots+y_m^2=0.
\]
In the plane, $A_1$ is a node and $A_2$ is a cusp. Since $y_1y_2=\big(\tfrac{y_1+y_2}2\big)^2+\big(i\tfrac{y_1-y_2}2\big)^2$, the surface $bz^3+y_1y_2=0$ in the three variables $(z,y_1,y_2)$ has an $A_2$ singularity at the origin.

A \emph{bouquet} of spheres is the space obtained from a disjoint union of spheres by identifying one point of each. The \emph{reduced Euler characteristic} of a space $T$ is $\widetilde\chi(T)=\chi(T)-1$, it vanishes when $T$ is contractible.

\begin{theorem}[Milnor {\cite{M68}}]\label{thm:Milnor}
Let $\phi$ be a holomorphic function defined near $0\in\cc^m$ with $\phi(0)=0$ and an isolated critical point at $0$. For $0<|\varepsilon|\ll\delta\ll1$, the Milnor fibre $\mathcal F=\phi^{-1}(\varepsilon)\cap B_\delta$ is homotopy equivalent to a bouquet of $\mu$ spheres of dimension $m-1$, where
\[
\mu=\dim_\cc\cc\{y_1,\dots,y_m\}\big/\big(\partial\phi/\partial y_1,\dots,\partial\phi/\partial y_m\big)
\]
is the \emph{Milnor number}. Hence $\widetilde\chi(\mathcal F)=(-1)^{m-1}\mu$.
\end{theorem}

For $A_k$ the Jacobian ideal is $(y_1^k,y_2,\dots,y_m)$, so $\mu=k$. For the $A_2$ singularity in three variables, $\mathcal F\simeq S^2\vee S^2$ and $\widetilde\chi(\mathcal F)=2$. For the node in two variables $\widetilde\chi=-1$, and for the cusp in two variables $\widetilde\chi=-2$.

A variety has a \emph{transverse $A_k$ singularity along} a smooth subvariety $\Sigma$ if near each point of $\Sigma$ it is the product of an $A_k$ singularity with $\Sigma$. That is, near each point of $\Sigma$ there are local coordinates $(y_1,\dots,y_m,s_1,\dots,s_r)$ in which the variety has equation $\phi(y_1,\dots,y_m)=0$, where $\phi$ has an $A_k$ singularity at $0$, and $\Sigma=\{y=0\}$.

\subsection{Euler characteristics of singular hypersurfaces}

All smooth hypersurfaces of a given degree in $\pp^n$ have the same Euler characteristic (Section~\ref{subsec:chern}). A singular hypersurface differs from this value, and the difference is a sum of contributions from its singular points. Near an isolated singular point $p$, a small ball in the singular hypersurface is a cone, so it is contractible. In a nearby smooth hypersurface the ball is replaced by the Milnor fibre. So each isolated singular point changes the Euler characteristic by $\widetilde\chi$ of its Milnor fibre.

\begin{example}\label{ex:nodalcubic}
\leavevmode
\begin{enumerate}
\item A nodal plane cubic is $\pp^1$ with two points identified, so $\chi=1$. A smooth cubic has $\chi=0$, and $0-1=-1$ is $\widetilde\chi$ of the node.
\item A cuspidal plane cubic is homeomorphic to $\pp^1$, so $\chi=2$, and $0-2=-2$ is $\widetilde\chi$ of the cusp.
\item A quadric cone in $\pp^3$ is a vertex together with a $\cc$-bundle over a conic, so $\chi=1+2=3$. A smooth quadric has $\chi=4$, and $4-3=1$ is $\widetilde\chi$ of $A_1$ in three variables.
\item Let $V\subset\pp^3$ be the union of two planes and $W$ a general smooth quadric, transverse to the line $S$ where the planes meet. Then $\chi(V)=3+3-2=4$ and $\chi(W)=4$, so the difference is $0$, although $V$ is singular along $S$. Here the singularities are not isolated: $V$ has a node in a slice transverse to $S$, with $\widetilde\chi=-1$. The quadric $W$ meets $S$ in two points, so $\chi(S\setminus W)=2-2=0$, and the difference is $(-1)\cdot\chi(S\setminus W)=0$. Using $\chi(S)=2$ in place of $\chi(S\setminus W)$ would give $-2$, which is wrong. Theorem~\ref{thm:PP} below is the general statement.
\end{enumerate}
\end{example}

The general statement, for non-isolated singularities, is due to Parusi\'nski and Pragacz. To state it we need one more notion. A \emph{stratification} of $V$ is a decomposition of $V$ into finitely many disjoint smooth subvarieties, the \emph{strata}. It is a \emph{Whitney stratification} if every pair of strata $S,S'$ with $S\subset\overline{S'}$ satisfies \emph{Whitney's condition (b)}: if points $x_i\in S'$ and $y_i\in S$ both converge to a point $x\in S$, the secant lines through $x_i$ and $y_i$ converge to a line $L$, and the tangent spaces $T_{x_i}S'$ converge to a space $T$, then $L\subset T$. Condition (b) implies \emph{condition (a)}: in the same situation, $T_xS\subset T$. Here limits are taken in local coordinates, and the conditions do not depend on the choice of coordinates \cite{M19, D92}. The consequence we need is that $V$ has the same local structure at all points of a stratum, in particular the Milnor fibre of $V$ in a slice transverse to the stratum is the same at all its points. In this paper there are only two strata, the smooth locus of $V$ and a smooth singular locus $\Sigma$ near which $V$ is a product of $\Sigma$ with a fixed isolated singularity, and such a stratification is a Whitney stratification. We use the result in the following form.

\begin{theorem}[{\cite{PP01}}, see {\cite[Theorem~4.2]{MRW20a}} and {\cite[Theorem~10.4.4]{M19}}]\label{thm:PP}
Let $Z$ be a smooth projective variety, let $V\subset Z$ be a very ample divisor with a Whitney stratification $\{S\}$, and let $W$ be a smooth divisor linearly equivalent to $V$ and transverse to every stratum. Then
\[
\chi(W)-\chi(V)=\sum_S\mu_S\,\chi(S\setminus W),
\]
where $\mu_S$ is the reduced Euler characteristic of the Milnor fibre of $V$ at a point of $S$, computed in a normal slice to $S$. If $V$ is reduced, then $\mu_S=0$ for the open stratum.
\end{theorem}

The points of $S\cap W$ do not contribute. Heuristically, consider the pencil $V+tW'$ with $W'$ general. Its members all pass through the base points $V\cap W'$, and at a base point the family is not a smoothing. In the product situation above, $W'$ is transverse to $\Sigma$, so its local equation $\psi$ can be taken as a coordinate along $\Sigma$, and $\phi$ depends only on the coordinates $y$ of the normal slice. The family is $\phi(y)+t\psi=0$, which for $t\neq0$ is the graph of $\psi=-\phi(y)/t$ over the other coordinates, hence smooth and locally contractible, just like the cone in $V$.

%%%%%%%%%%%%%%%%
\section{The Euler characteristic at infinity}\label{sec:master}

In this section $g$ is an arbitrary cubic form in $n$ variables, $b\neq0$, and $X=V(b+g)\subset\cc^n$, with the standard metric. We use the notation of Section~\ref{sec:proj}: $\Xbar=V(F)$ with $F=bX_0^3+G$, the cubic at infinity $\partial\Xbar=V(G)\subset\Hinf$, its singular locus $\Sigma_G$, the isotropic quadric $\Omega$, and the closed sphere $\Qbar$. Put
\[
Y=\Xbar\cap\Qbar\subset\pp^n,
\]
the \emph{compactified metric section}. For general $(\beta,\beta_0)$ the quadric $\Qbar$ is smooth (Lemma~\ref{lem:spheres}) and has no common component with $\Xbar$, so $Y$ is a complete intersection of a quadric and a cubic, of dimension $n-2$ and degree $6$. Its affine part is $X\cap Q_\beta$, and its part at infinity is $\partial Y=V(G)\cap\Omega$ by Lemmas~\ref{lem:closure} and~\ref{lem:spheres}.

\subsection{The main identity}

\begin{proposition}\label{prop:master}
For general $(\beta,\beta_0)$,
\[
\EDdeg(X)=(-1)^{n-1}\Big[\underbrace{\chi(X)}_{\rm(A)}+\underbrace{\chi(\partial Y)}_{\rm(B)}-\underbrace{\chi(Y)}_{\rm(C)}\Big],
\]
where $\partial Y=V(G)\cap\Omega$.
\end{proposition}

\begin{proof}
$X$ is smooth by Lemma~\ref{lem:smooth} and closed, and $\dim X=n-1$. By Theorem~\ref{thm:MRW} and additivity,
\[
\EDdeg(X)=(-1)^{n-1}\big[\chi(X)-\chi(X\cap Q_\beta)\big].
\]
Now $X\cap Q_\beta=Y\cap U_0=Y\setminus\partial Y$, and
\[
\partial Y=\partial\Xbar\cap\partial\Qbar=V(G)\cap\Omega
\]
by Lemmas~\ref{lem:closure} and~\ref{lem:spheres}. By additivity, $\chi(X\cap Q_\beta)=\chi(Y)-\chi(\partial Y)$.
\end{proof}

We call Proposition~\ref{prop:master} the \emph{main identity}. It is a direct consequence of Theorem~\ref{thm:MRW}, and it holds for every cubic form $g$. All three terms are determined by the geometry at infinity. Term (A) is computed by the cyclic covering (Corollary~\ref{cor:cover}). Term (B) is a computation inside $\pp^{n-1}$: it measures how the cubic at infinity meets the isotropic quadric. Term (C) is the Euler characteristic of a complete intersection of type $(2,3)$, which is $\chi_{2,3}(n)$ if $Y$ is smooth and must be corrected for the singularities of $Y$ otherwise (Lemmas~\ref{lem:singY}--\ref{lem:correction}).

\begin{corollary}[Term (A)]\label{cor:cover}
$\chi(X)=3\,\chi\big(\pp^{n-1}\setminus V(G)\big)=3\big(n-\chi(V(G))\big)$. For a form $g$ of degree $e$ the factor $3$ is replaced by $e$.
\end{corollary}

\begin{proof}
By Proposition~\ref{prop:cyclic} the map $X\to\pp^{n-1}\setminus V(G)$ is an unramified covering of degree three. The Euler characteristic is multiplicative for coverings and additive, and $\chi(\pp^{n-1})=n$.
\end{proof}

\begin{example}\label{ex:guide4}
For the running example with nonisotropic forms $\ell_i$: $V(G)$ is three points, so (A) is $3(2-3)=-3$, in agreement with Example~\ref{ex:guide3}, and (B) is $0$ (Example~\ref{ex:guide2}). Here $Y$ is the intersection of a cubic and a conic in $\pp^2$, which is six points by B\'ezout's theorem, they lie in the affine part, and for general $\beta$ they are distinct by Bertini's theorem. So (C) is $6$, and
\[
\EDdeg(X)=-[-3+0-6]=9,
\]
in agreement with \eqref{eq:DHOST}. Lemma~\ref{lem:singY} below makes the Bertini step precise.
\end{example}

\subsection{The singular locus of $Y$}

\begin{lemma}\label{lem:singY}
Suppose that $E_G$ is finite. Then for general $(\beta,\beta_0)$,
\[
\Sing(Y)=\Sigma_G\cap\Omega.
\]
\end{lemma}

\begin{proof}
\emph{Away from $\Omega$.} By Lemma~\ref{lem:singXbar}, $\Xbar\setminus\Sigma_G$ is smooth. The closed spheres form a linear system with base locus $\Omega$ (Lemma~\ref{lem:spheres}). By Bertini's theorem, applied on $\Xbar\setminus\Sigma_G$, the intersection $Y$ is smooth at every point not in $\Sigma_G\cup\Omega$. Points of $\Sigma_G$ not on $\Omega$ do not lie on $Y$, since $\partial Y\subset\Omega$.

\emph{On $\Omega$.} Let $p=[0:x]\in Y$, so that $G(x)=0$ and $x\cdot x=0$. In the coordinates $(X_0,\dots,X_n)$,
\[
\nabla F(p)=\big(0,\nabla G(x)\big)\quad\text{and}\quad\nabla N_\beta(p)=\big(-2\beta\cdot x,\,2x\big).
\]
The first entry of $\nabla F(p)$ vanishes because $\partial F/\partial X_0=3bX_0^2$. If $\nabla G(x)=0$, then $p\in\Sigma_G\cap\Omega$ and $p$ is a singular point of $\Xbar$, hence of $Y$. If $\nabla G(x)\neq0$, the two gradients are proportional exactly when $\beta\cdot x=0$ and $\nabla G(x)=2\mu x$ for some $\mu\neq0$, the second condition says $[x]\in E_G$. Since $E_G$ is finite, the condition $\beta\cdot x=0$ for some $[x]\in E_G$ defines finitely many hyperplanes in the space of centres $\beta$, and a general $\beta$ avoids all of them.
\end{proof}

The lemma separates the possible singular points of $Y$ into two kinds. Points of $\Sigma_G\cap\Omega$, where the cubic at infinity is itself singular and lies on the isotropic quadric, are singular on $Y$ for every sphere. Points of $E_G$, where the cubic at infinity is smooth but tangent to $\Omega$, are singular on $Y$ only for special spheres: moving the centre $\beta$ tilts the tangent hyperplane of $\Qbar$ at the points of $\Omega$. A general sphere avoids them, provided there are finitely many.

If $E_G$ is infinite the lemma fails. For example, if $g=(w\cdot x)(x\cdot x)$ then $V(G)=V(w\cdot X)\cup\Omega$ contains the whole isotropic quadric, and at a point $[x]\in\Omega$ with $w\cdot x\neq0$ we have $\nabla G(x)=2(w\cdot x)x$. So $E_G=\Omega\setminus V(w\cdot X)$, which is finite for $n=2$ but infinite for $n\ge3$. This is why the main identity will only be evaluated on the reduced models of Section~\ref{sec:reduction}, see Remark~\ref{rem:whyreduce}.

\subsection{Transverse $A_2$ singularities at infinity}

We now describe $Y$ near the points of $\Sigma_G\cap\Omega$, in the case that occurs for attention: the cubic at infinity is reducible, $G=G_1G_2$, and its singular locus contains the intersection of the two components.

\begin{lemma}\label{lem:A2}
Let $G=G_1G_2$ with $G_1,G_2$ forms, and let $p=[0:x]\in\Omega$ with $G_1(x)=G_2(x)=0$. Suppose that
\begin{enumerate}
\item $\nabla G_1(x)$ and $\nabla G_2(x)$ are linearly independent, and
\item $x\notin\Span\big(\nabla G_1(x),\nabla G_2(x)\big)$.
\end{enumerate}
Then there are local coordinates $(z,y_1,y_2,y_3,s_1,\dots,s_{n-4})$ on $\pp^n$ centred at $p$ in which
\[
\Qbar=\{y_3=0\},\quad\Xbar=\{bz^3+y_1y_2=0\}\quad\text{and}\quad Y=\{y_3=0,\ bz^3+y_1y_2=0\}.
\]
In particular, near $p$, $Y$ has a transverse $A_2$ singularity along the smooth subvariety $\{z=y_1=y_2=y_3=0\}=V(G_1,G_2)\cap\Omega$, which has dimension $n-4$.
\end{lemma}

Before the proof we explain the hypotheses. The point $p$ lies on both components $V(G_1)$ and $V(G_2)$ of the cubic at infinity. Hypothesis~(1) says that both components are smooth at $p$ and intersect transversely there. So near $p$ the cubic at infinity has the simplest possible singularity: two smooth sheets crossing along the smooth subvariety $V(G_1,G_2)$, with a node $y_1y_2=0$ in the normal direction. By \eqref{eq:localinfinity}, the closure $\Xbar$ then has local equation exactly $bz^3+y_1y_2=0$, with no correction terms, because $g$ is homogeneous. So a node of the cubic at infinity becomes a transverse $A_2$ singularity of $\Xbar$, as expected for a triple cover whose branch locus has a node (Proposition~\ref{prop:cyclic}).

Hypothesis~(2) is a transversality condition inside $\Hinf$. The tangent space to $V(G_1,G_2)$ at $[x]$ is $\{y:\nabla G_1(x)\cdot y=\nabla G_2(x)\cdot y=0\}$, and the tangent hyperplane to $\Omega$ is $x^\perp$. Taking annihilators, $T_{[x]}V(G_1,G_2)\subset x^\perp$ if and only if $x\in\Span(\nabla G_1(x),\nabla G_2(x))$. So (2) says exactly that $\Omega$ intersects the singular locus $V(G_1,G_2)$ of the cubic at infinity transversely at $p$.

The proof rests on the holomorphic inverse function theorem, in the following form: if $\phi_1,\dots,\phi_r$ are holomorphic functions near a point $p$ of an $m$-dimensional complex manifold that vanish at $p$ and whose differentials at $p$ are linearly independent, then there are further functions $\phi_{r+1},\dots,\phi_m$ such that $(\phi_1,\dots,\phi_m)$ is a system of local coordinates centred at $p$. Said differently, equations with independent gradients can be used as coordinates. For example, where two plane curves $\{a=0\}$ and $\{c=0\}$ cross transversely, $(a,c)$ are local coordinates, and in them the curves are the two axes.

\begin{proof}
\emph{Step 1: an affine chart.} Choose $k$ with $x_k\neq0$. On $U_k=\{X_k\neq0\}$ the ratios $X_j/X_k$, $j\neq k$, are functions, and they are $n$ coordinates on $U_k\cong\cc^n$.

\emph{Step 2: four functions.} A form is not a function on $\pp^n$, but a form of degree $e$ divided by $X_k^e$ is a function on $U_k$. Let $e_1$ and $e_2$ be the degrees of $G_1$ and $G_2$, so that $e_1+e_2=3$, and set
\[
z=\frac{X_0}{X_k},\quad y_1=\frac{G_1}{X_k^{e_1}},\quad y_2=\frac{G_2}{X_k^{e_2}}\quad\text{and}\quad y_3=\frac{N-2X_0\,\beta\cdot X+\gamma X_0^2}{X_k^2}.
\]
All four vanish at $p$: $z$ because $p\in\Hinf$, $y_1$ and $y_2$ because $G_1(x)=G_2(x)=0$, and $y_3$ because $p\in\Omega\subset\Qbar$.

\emph{Step 3: independence.} The differentials of these functions at $p$ are, up to nonzero factors, given by the gradients of the numerators with respect to $(X_0,X_1,\dots,X_n)$, which are
\[
(1,0),\quad(0,\nabla G_1(x)),\quad(0,\nabla G_2(x))\quad\text{and}\quad(-2\beta\cdot x,\,2x).
\]
Subtracting a multiple of the first from the last, these four vectors are linearly independent if and only if $\nabla G_1(x)$, $\nabla G_2(x)$ and $x$ are linearly independent in $\cc^n$. This is hypotheses (1) and (2) together.

\emph{Step 4: a coordinate system.} By the inverse function theorem there are $n-4$ further functions $s_1,\dots,s_{n-4}$, which can be taken to be general linear combinations of the $X_j/X_k$, such that $(z,y_1,y_2,y_3,s_1,\dots,s_{n-4})$ are local coordinates centred at $p$. The $s_i$ are coordinates along the locus $z=y_1=y_2=y_3=0$, which is $V(G_1,G_2)\cap\Omega$.

\emph{Step 5: the equations.} By definition $\Qbar=\{y_3=0\}$. And
\[
\frac{F}{X_k^3}=b\Big(\frac{X_0}{X_k}\Big)^3+\frac{G_1G_2}{X_k^3}=bz^3+y_1y_2.\qedhere
\]
\end{proof}

For attention, $G_1=L$ is linear and $G_2=H$ is quadratic, so $y_1=L/X_k$ and $y_2=H/X_k^2$.

\begin{remark}\label{rem:n345}
Lemma~\ref{lem:A2} is a statement at one point. Suppose now that $G=G_1G_2$, that $E_G$ is finite, that neither $V(G_1)$ nor $V(G_2)$ has a singular point on $\Omega$ outside $V(G_1,G_2)$, and that hypotheses (1) and (2) of Lemma~\ref{lem:A2} hold at every point of $V(G_1,G_2)\cap\Omega$. Then by Lemma~\ref{lem:singY}, for general $\beta$ the singular locus of $Y$ is the set $V(G_1,G_2,N)\subset\Hinf=\pp^{n-1}$, and where it is nonempty it is smooth of dimension $n-4$. Without these assumptions $V(G)$ can have further singular points on $\Omega$. For attention they are verified in Propositions~\ref{prop:17} and~\ref{prop:20}.
\begin{enumerate}
\item For $n\le3$ it is empty, and $Y$ is smooth.
\item For $n=4$ it is a finite set of points, and $Y$ is a surface with an $A_2$ singularity $bz^3+y_1y_2=0$ at each. For attention $G_1$ is linear and $G_2$ is quadratic, so there are $1\cdot2\cdot2=4$ points. By Lemma~\ref{lem:correction} below, $\chi(Y)=\chi_{2,3}(4)-2\cdot4=24-8=16$. As an independent check, a smooth complete intersection of type $(2,3)$ in $\pp^4$ is a K3 surface, with $\chi=24$. An $A_2$ point of a surface is a rational double point. It is resolved by replacing it with two rational curves meeting in a point, which raises $\chi$ by $2$. Resolving the four points of $Y$ gives $16+4\cdot2=24$, consistent with the fact that the minimal resolution of a K3 surface with rational double points is again a K3 surface.
\item For $n=5$ it is a curve, and near each of its points $Y$ is the product of the $A_2$ surface singularity with a disc. For attention it is the intersection of a hyperplane and two quadrics in $\pp^4$, an elliptic quartic curve. It has degree $4$ and $\chi=0$, so by Lemma~\ref{lem:correction} below, $\chi(Y)=-36-0+6\cdot4=-12$.
\end{enumerate}
\end{remark}

\subsection{Term (C): the correction}

\begin{lemma}\label{lem:correction}
Let $(\beta,\beta_0)$ be general. Suppose that $\Sigma=\Sing(Y)$ is a smooth closed subvariety of dimension $n-4$ and that $Y$ has a transverse $A_2$ singularity along $\Sigma$, so that a normal slice to $\Sigma$ in $\Qbar$ has dimension three. Then
\[
\chi(Y)=\chi_{2,3}(n)-2\,\chi(\Sigma\setminus D),
\]
where $D=\Sigma\cap V(G')$ for a general cubic form $G'$ on $\pp^n$. In particular:
\begin{enumerate}
\item if $\Sigma$ is finite, then $\chi(Y)=\chi_{2,3}(n)-2|\Sigma|$,
\item if $\Sigma$ is a smooth curve of degree $e$, then $\chi(Y)=\chi_{2,3}(n)-2\chi(\Sigma)+6e$.
\end{enumerate}
\end{lemma}

\begin{proof}
Apply Theorem~\ref{thm:PP} with $Z=\Qbar$, which is smooth, $V=Y\in|\OO_{\Qbar}(3)|$, which is very ample, and $W=\Qbar\cap V(G')$. The stratification $\{Y\setminus\Sigma,\Sigma\}$ is a Whitney stratification, since along $\Sigma$ the variety $Y$ is locally a product. By Bertini's theorem a general $W$ is smooth and transverse to both strata, and $\chi(W)=\chi_{2,3}(n)$. A normal slice to $\Sigma$ in $\Qbar$ has coordinates $(z,y_1,y_2)$, in which $Y$ is the $A_2$ singularity $bz^3+y_1y_2=0$, its Milnor fibre has reduced Euler characteristic $2$ (Theorem~\ref{thm:Milnor}). Hence $\chi(W)-\chi(Y)=2\chi(\Sigma\setminus W)$, and $\Sigma\cap W=D$. If $\Sigma$ is finite, a general cubic misses it, so $D=\emptyset$. If $\Sigma$ is a smooth curve of degree $e$, a general cubic intersects it transversely in $3e$ points, so $\chi(\Sigma\setminus D)=\chi(\Sigma)-3e$.
\end{proof}

\begin{remark}
The points of $D$ are where the correction sees the global geometry of $\Sigma$. If $\Sigma$ is an elliptic curve, then $\chi(\Sigma)=0$, and replacing $\Sigma\setminus D$ by $\Sigma$ would wrongly give no correction at all. The correct value is $6e$, twice the degree of $\OO_\Sigma(3)$.
\end{remark}

\subsection{General hypersurfaces}\label{subsec:generalcubic}

We now recover the formula \eqref{eq:DHOST} of \cite{DHOST16} from the main identity. A general hypersurface is not of the form $V(b+g)$, but the proof of Proposition~\ref{prop:master} does not use this form. It uses only that $X$ is smooth and closed, together with Theorem~\ref{thm:MRW} and Lemmas~\ref{lem:closure} and~\ref{lem:spheres}. So for every smooth hypersurface $X=V(f)\subset\cc^n$ of degree $e$, with part of top degree $f_e$ and $Y=\Xbar\cap\Qbar$,
\begin{equation}\label{eq:mainaffine}
\EDdeg(X)=(-1)^{n-1}\big[\chi(X)+\chi(\partial Y)-\chi(Y)\big],\quad\text{where}\quad\partial Y=V(f_e)\cap\Omega.
\end{equation}

\begin{proposition}\label{prop:generalcubic}
Let $X\subset\cc^n$ be a general hypersurface of degree $e\ge2$, and put $a=e-1$. Then the three terms of \eqref{eq:mainaffine} are
\[
\chi(X)=1-(-a)^n,\quad\chi(\partial Y)=\chi_{2,e}(n-1)\quad\text{and}\quad\chi(Y)=\chi_{2,e}(n),
\]
and
\[
\EDdeg(X)=e\sum_{i=0}^{n-1}(e-1)^i.
\]
\end{proposition}

\begin{proof}
For $n=1$, $X$ consists of $e$ points, each of which is a critical point, and both sides equal $e$. Let $n\ge2$.

\emph{Genericity.} For general $f$ the hypersurfaces $\Xbar\subset\pp^n$ and $V(f_e)\subset\pp^{n-1}$ are smooth. We claim that there is no point $[x]\in\Omega$ at which $\nabla f_e(x)$ is a multiple of $x$. Consider the incidence variety of pairs $(G,[x])$ with $G$ a form of degree $e$, $[x]\in\Omega$ and $\nabla G(x)\in\cc x$. For fixed $x\neq0$ the linear map $G\mapsto\nabla G(x)$ is onto $\cc^n$: if $x_1\neq0$, the forms $X_1^e$ and $X_1^{e-1}X_j$ have gradients $e\,x_1^{e-1}e_1$ and $(e-1)x_1^{e-2}x_je_1+x_1^{e-1}e_j$ at $x$. So for fixed $[x]\in\Omega$ the condition $\nabla G(x)\in\cc x$ imposes $n-1$ independent linear conditions on $G$. Since $\dim\Omega=n-2$, the image of the incidence variety in the space of forms has codimension at least one, which proves the claim.

\emph{The varieties $\partial Y$ and $Y$ are smooth.} A point $[x]$ of $\partial Y=V(f_e)\cap\Omega$ is singular on this intersection exactly when $\nabla f_e(x)$ and $x$ are linearly dependent, which is excluded. So $\partial Y$ is a smooth complete intersection of a quadric and a hypersurface of degree $e$ in $\pp^{n-1}$. By Bertini's theorem, applied on the smooth variety $\Xbar$ to the linear system of Lemma~\ref{lem:spheres}, $Y$ is smooth away from $\Omega$. At a point $p=[0:x]\in\partial Y$ the gradients of the equations of $\Xbar$ and $\Qbar$ are $(*,\nabla f_e(x))$ and $(-2\beta\cdot x,2x)$, which are linearly independent since $\nabla f_e(x)$ is not a multiple of $x$. So $Y$ is a smooth complete intersection of a quadric and a hypersurface of degree $e$ in $\pp^n$. This gives the stated values of $\chi(\partial Y)$ and $\chi(Y)$.

\emph{Generating functions.} For a power series $p(h)$, the coefficient $\coef{k}p(h)$ is the residue of $p(h)\,h^{-k-1}\,dh$ at $h=0$. Substitute $h=t/(1-t)$, so that $1+h=(1-t)^{-1}$, $1+2h=(1+t)(1-t)^{-1}$, $1+eh=(1+at)(1-t)^{-1}$ and $dh=(1-t)^{-2}dt$. Then \eqref{eq:chie} becomes
\[
\chi_e(m)=e\,[t^{m-1}]\,\frac1{(1-t)^2(1+at)}\quad\text{and}\quad\chi_{2,e}(m)=2e\,[t^{m-2}]\,\frac1{(1-t)^2(1+t)(1+at)},
\]
where $[t^k]$ denotes the coefficient of $t^k$.

\emph{Term (A).} Since $X=\Xbar\setminus V(f_e)$, and multiplying a power series by $1-t$ replaces the coefficient of $t^k$ by its difference with the coefficient of $t^{k-1}$,
\[
\chi(X)=\chi_e(n)-\chi_e(n-1)=e\,[t^{n-1}]\,\frac1{(1-t)(1+at)}=e\sum_{j=0}^{n-1}(-a)^j=1-(-a)^n,
\]
where the last step uses $e=1+a$.

\emph{Terms (B) and (C).} In the same way,
\[
\chi(\partial Y)-\chi(Y)=\chi_{2,e}(n-1)-\chi_{2,e}(n)=-2e\,[t^{n-2}]\,\frac1{(1-t^2)(1+at)}=-2e\,(-1)^n\,T_n,
\]
where $T_n=a^{n-2}+a^{n-4}+\cdots$, the sum ending at $1$ if $n$ is even and at $a$ if $n$ is odd.

\emph{The sum.} By \eqref{eq:mainaffine},
\[
\EDdeg(X)=(-1)^{n-1}\big[1-(-a)^n-2e\,(-1)^nT_n\big]=a^n+(-1)^{n-1}+2(a+1)T_n.
\]
If $n$ is even then $(a+1)T_n=a^{n-1}+a^{n-2}+\dots+1$, and if $n$ is odd then $(a+1)T_n=a^{n-1}+a^{n-2}+\dots+a$. In both cases
\[
\EDdeg(X)=a^n+1+2\sum_{i=1}^{n-1}a^i=(a+1)\sum_{i=0}^{n-1}a^i=e\sum_{i=0}^{n-1}(e-1)^i.\qedhere
\]
\end{proof}

For cubics, $a=2$ and the three terms are $\chi(X)=1-(-2)^n$, $\chi_{2,3}(n-1)$ and $\chi_{2,3}(n)$. For $n=2,3,4,5$ this gives
\[
-[-3+0-6]=9,\quad[9+6+6]=21,\quad-[-15-6-24]=45\quad\text{and}\quad[33+24+36]=93.
\]
For special cubics the three terms change, and comparing them term by term with these values explains where the missing critical points go (Section~\ref{sec:defect}).

%%%%%%%%%%%%%%%%
\section{Reduction to six base cases}\label{sec:reduction}

In this section we show that the ED degree of the attention boundary \eqref{eq:boundary}, for every $(t,d)$, equals the ED degree of a hypersurface of the same form in an affine space of dimension at most five. There are six such hypersurfaces, one for each entry of the table in Theorem~\ref{thm:main}, each depending on general coefficients, we call them the six \emph{base cases}. The reduction rests on two observations: the critical points are confined to a small subspace determined by the data, and coordinates on which the boundary does not depend can be discarded.

\subsection{A coordinate-free model}

Let $V$ be a finite-dimensional complex vector space with a nondegenerate symmetric bilinear form $\langle\ ,\ \rangle$, let $\mathcal S$ be a self-adjoint operator on $V$, let $\hat q\in V$, and let $b\neq0$. Consider
\begin{equation}\label{eq:abstractboundary}
f(x)=b+\langle\hat q,x\rangle\langle\mathcal Sx,x\rangle\quad\text{and}\quad X=V(f)\subset V.
\end{equation}
By \eqref{eq:operatorform} the attention boundary has this form, with $V=\cc^{d\times t}$, the Frobenius form, $\mathcal S(x)=Sx$ and $\hat q=qw^{\mathsf T}$. By Lemma~\ref{lem:smooth}, $X$ is smooth.

Assume that $\mathcal S$ is diagonalisable, and let $s_1,\dots,s_m$ be its distinct eigenvalues and $E_1,\dots,E_m$ the corresponding eigenspaces. Over $\cc$ a self-adjoint operator need not be diagonalisable. For attention it is, for general weights, and for all real weights with $v,k$ not parallel (Section~\ref{subsec:consequences}). Since $\mathcal S$ is self-adjoint, for $x\in E_i$ and $y\in E_j$ we have
\[
s_i\langle x,y\rangle=\langle\mathcal Sx,y\rangle=\langle x,\mathcal Sy\rangle=s_j\langle x,y\rangle,
\]
so the eigenspaces are pairwise orthogonal. Since $V=E_1\oplus\dots\oplus E_m$ is nondegenerate, each $E_i$ is nondegenerate: a vector of $E_i$ orthogonal to $E_i$ is orthogonal to all of $V$. For $x\in V$ we write $x_i$ for its component in $E_i$. As in \eqref{eq:operatorform} put $\ell(x)=\langle\hat q,x\rangle$ and $h(x)=\langle\mathcal Sx,x\rangle$, so that
\[
\nabla f(x)=h(x)\,\hat q+2\ell(x)\,\mathcal Sx.
\]

\begin{lemma}[Free factors]\label{lem:freefactor}
Let $V=V_1\perp V_2$ be an orthogonal decomposition into nondegenerate subspaces, and suppose that $f(x_1+x_2)=f_1(x_1)$ depends only on the component in $V_1$. Then $X=X_1\times V_2$ with $X_1=V(f_1)\subset V_1$, and $\EDdeg(X)=\EDdeg(X_1)$.
\end{lemma}

\begin{proof}
Here $\nabla f(x)=\nabla f_1(x_1)\in V_1$. The $V_2$-component of $x-u=\lambda\nabla f(x)$ is $x_2=u_2$, and the $V_1$-component is the ED system for $X_1$ with data $u_1$. So the critical points for $(X,u)$ are $\{x_1+u_2\}$, with $x_1$ running over the critical points for $(X_1,u_1)$. The data $u$ whose component $u_1$ lies in a given dense open subset of $V_1$ form a dense open subset of $V$, so general data $u$ has general component $u_1$.
\end{proof}

\subsection{Confinement and restriction}

\begin{definition}
The \emph{subspace generated by the data} $u\in V$ is
\[
W(u)=\bigoplus_{i=1}^m\Span(\hat q_i,u_i).
\]
It is the smallest $\mathcal S$-invariant subspace containing $\hat q$ and $u$, and $W(u)\cap E_i$ has dimension at most $\min(\dim E_i,2)$.
\end{definition}

We call $u$ \emph{admissible} if for every $i$ with $\dim E_i\ge2$ the vectors $\hat q_i,u_i$ span a nondegenerate plane, and for every $i$ with $\dim E_i=1$ at least one of $\hat q_i,u_i$ is nonzero. This is a nonempty Zariski-open condition on $u$, provided each $\hat q_i$ with $\dim E_i\ge 2$ is nonzero, which we assume.

\begin{lemma}[Confinement]\label{lem:confinement}
If $u$ is admissible, every ED critical point of $(X,u)$ lies in $W(u)$.
\end{lemma}

\begin{proof}
Write $\ell=\ell(x)$ and $h=h(x)$. The ED equation $x-u=\lambda\nabla f(x)$ reads $(I-2\lambda\ell\mathcal S)x=u+\lambda h\hat q$. Its component in $E_i$ is
\[
(1-2\lambda\ell s_i)\,x_i=u_i+\lambda h\,\hat q_i.
\]
If $1-2\lambda\ell s_i\neq0$, then $x_i\in\Span(\hat q_i,u_i)$. If $1-2\lambda\ell s_i=0$, then $u_i=-\lambda h\hat q_i$ is a multiple of $\hat q_i$, this is excluded by admissibility when $\dim E_i\ge2$, and when $\dim E_i=1$ we have $x_i\in E_i=\Span(\hat q_i,u_i)$ anyway, by admissibility.
\end{proof}

\begin{lemma}[Restriction]\label{lem:restriction}
Let $W\subset V$ be a nondegenerate $\mathcal S$-invariant subspace containing $\hat q$ and $u$. A point $x\in W$ is an ED critical point of $(X,u)$ if and only if it is an ED critical point of $(X\cap W,u)$ in $W$.
\end{lemma}

\begin{proof}
For $x\in W$ we have $\nabla f(x)=h(x)\hat q+2\ell(x)\mathcal Sx\in W$. The gradient of $f|_W$ with respect to the restricted form is the orthogonal projection of $\nabla f(x)$ to $W$, so it equals $\nabla f(x)$. Also $x-u\in W$. So the two systems of equations coincide. Finally, $X\cap W=V(f|_W)$ is smooth by Lemma~\ref{lem:smooth}.
\end{proof}

If $u$ is admissible then $W(u)$ is nondegenerate, being an orthogonal sum of nondegenerate pieces. Lemmas~\ref{lem:confinement} and~\ref{lem:restriction} therefore show that, for admissible $u$, the ED critical points of $(X,u)$ are exactly the ED critical points of $X\cap W(u)$ for the same data. The hypersurface $X\cap W(u)$ has the same form \eqref{eq:abstractboundary}, with each eigenspace $E_i$ replaced by $W(u)\cap E_i$, of dimension $\min(\dim E_i,2)$.

\subsection{Stabilisation}

\begin{theorem}\label{thm:stabilization}
In the setting above, assume that $\hat q_i\neq0$ whenever $\dim E_i\ge2$. Let $V'\subset V$ be an $\mathcal S$-invariant subspace containing $\hat q$ such that each $V'\cap E_i$ is nondegenerate of dimension $\min(\dim E_i,2)$. Then
\[
\EDdeg(X)=\EDdeg(X\cap V').
\]
In particular, $\EDdeg(X)$ does not change if an eigenspace of dimension at least two is enlarged.
\end{theorem}

Here \emph{enlarging} an eigenspace $E_i$ means replacing it by a larger nondegenerate space on which $\mathcal S$ still acts by the scalar $s_i$, with $\hat q$ unchanged. For attention, the eigenspaces $E_1$ and $E_2$ have dimension $t$ (Section~\ref{subsec:consequences}), so adding a token enlarges both. It also changes $\hat q=qw^{\mathsf T}$, since $w$ gains an entry, but the weights remain general. So the ED degree for general weights does not change once $t\ge2$ (Theorem~\ref{thm:basecases}).

\begin{proof}
Fix $i$ with $\dim E_i\ge2$, and let $\Pi\subset E_i$ be a nondegenerate plane containing $\hat q_i$. We claim that the pairs of values $\big(\langle\hat q_i,u'\rangle,\langle u',u'\rangle\big)$ attained by vectors $u'\in\Pi$ that span $\Pi$ together with $\hat q_i$ are exactly the pairs $(\sigma,\tau)\in\cc^2$ with
\begin{equation}\label{eq:gram}
\langle\hat q_i,\hat q_i\rangle\,\tau-\sigma^2\neq0.
\end{equation}
The left side of \eqref{eq:gram} is the Gram determinant of $\hat q_i$ and $u'$, which is nonzero exactly when they span the nondegenerate plane $\Pi$. So only such pairs occur. Conversely, if $\hat q_i$ is nonisotropic, write $u'=\alpha\hat q_i+\beta e$ with $e\perp\hat q_i$ and $\langle e,e\rangle=1$, the values are $\big(\alpha\langle\hat q_i,\hat q_i\rangle,\ \alpha^2\langle\hat q_i,\hat q_i\rangle+\beta^2\big)$, and every pair is attained. If $\hat q_i$ is isotropic, then $\Pi$ has a basis $\hat q_i,e'$ with $\langle e',e'\rangle=0$ and $\langle\hat q_i,e'\rangle=1$, for $u'=\alpha\hat q_i+\beta e'$ the values are $(\beta,2\alpha\beta)$, and every pair with $\sigma\neq0$ is attained, which is condition \eqref{eq:gram} in this case. This proves the claim. In particular the set of pairs does not depend on the plane $\Pi$.

Let $u$ be admissible. For each $i$ with $\dim E_i\ge2$, the planes $\Span(\hat q_i,u_i)$ and $V'\cap E_i$ are nondegenerate planes containing $\hat q_i$. By the claim we may choose $u_i'\in V'\cap E_i$ with the same values as $u_i$. Then $\hat q_i\mapsto\hat q_i$, $u_i\mapsto u_i'$ is an isometry between the two planes, and by Witt's theorem it extends to an isometry of $E_i$. For $\dim E_i=1$ take the identity. Together these give an isometry $\phi$ of $V$ that commutes with $\mathcal S$, fixes $\hat q$, and maps $W(u)$ onto $V'$. Then $f\circ\phi=f$, so $\phi$ maps the ED critical points of $(X\cap W(u),u)$ bijectively to those of $(X\cap V',\phi(u))$.

By the discussion after Lemma~\ref{lem:restriction}, the number of ED critical points of $(X,u)$, for admissible $u$, equals the number for $(X\cap V',\phi(u))$. This number depends only on the invariants
\[
\big(\langle\hat q_i,u_i\rangle,\ \langle u_i,u_i\rangle\big)_{i=1}^m,
\]
since these determine $\phi(u)$ up to isometries of $V'$ commuting with $\mathcal S$ and fixing $\hat q$. By the claim, the invariants of admissible data in $V$ and of admissible data in $V'$ fill the same set. Hence the set of invariants coming from general $u\in V$, where the count is $\EDdeg(X)$, and the set coming from general $u'\in V'$, where the count is $\EDdeg(X\cap V')$, both contain dense open subsets of this set by Chevalley's theorem, and so they meet. The two ED degrees are equal.
\end{proof}

\begin{remark}\label{rem:transfer}
Theorem~\ref{thm:stabilization} is a \emph{transfer principle} in the sense of Drusvyatskiy, Lee, Ottaviani and Thomas \cite{DLOT17} and of Bik and Draisma \cite{BD18}. Let $G$ be the group of isometries of $V$ that commute with $\mathcal S$ and fix $\hat q$. It is the product of the stabilisers of $\hat q_i$ in the orthogonal groups $O(E_i)$, and $X$ is $G$-stable because $f$ is $G$-invariant. The Main Theorem of \cite{BD18} states that $\EDdeg(X)=\EDdeg(X\cap V_0)$ for a subspace $V_0\subset V$, under two conditions: for general $v_0\in V_0$ the space $V$ is the orthogonal direct sum of $V_0$ and the tangent space at $v_0$ of the orbit $Gv_0$, and $G(X\cap V_0)$ is dense in $X$. Both hold for $V_0=V'$. The first is a computation with the Lie algebra of $G$ in each $E_i$: write $v$ for the component of $v_0$ in $E_i$, if $P=\Span(\hat q_i,v)$ is a nondegenerate plane, choose $h\in P$ with $h\cdot\hat q_i=0$ and $h\cdot v=1$, then for $z\in E_i$ orthogonal to $P$ the skew map $x\mapsto z\,(h\cdot x)-h\,(z\cdot x)$ of $E_i$ kills $\hat q_i$ and sends $v$ to $z$, and conversely every skew map that kills $\hat q_i$ sends $v$ into $P^\perp$. For the second, by Witt's theorem $GV'$ contains every $x$ such that $\hat q_i$ and $x_i$ span a nondegenerate plane whenever $\dim E_i\ge2$. The remaining $x$ lie on hypersurfaces defined by forms, namely the Gram determinants in \eqref{eq:gram}, and such a hypersurface contains no component of $X$ because $f(0)=b\neq0$. So Theorem~\ref{thm:stabilization} is an instance of the theorem of \cite{BD18}, and Lemmas~\ref{lem:confinement} and~\ref{lem:restriction} correspond to Lemmas~22 and~21 there. This includes isotropic $\hat q_i$, where $G$ is not reductive if $\dim E_i\ge3$: the Main Theorem of \cite{BD18} is stated for any complex algebraic group acting orthogonally. We have given a direct proof because it is short and self-contained.
\end{remark}

\subsection{Consequences for attention}\label{subsec:consequences}

Return to the attention boundary \eqref{eq:boundary}, with $\mathcal S(x)=Sx$ on $V=\cc^{d\times t}$ and $\hat q=qw^{\mathsf T}$. For general $v,k$ the matrix $S=\sym(vk^{\mathsf T})$ is diagonalisable with nonzero eigenvalues $s_1\neq s_2$ (if $d\ge2$), with nonisotropic eigenvectors $e_1,e_2$, which we normalise so that $e_i\cdot e_i=1$, and with kernel $K$ of dimension $d-2$. Indeed, $S$ preserves $\Span(v,k)$ and vanishes on its orthogonal complement, and its nonzero eigenvalues are $\tfrac12\big(k\cdot v\pm\sqrt{(v\cdot v)(k\cdot k)}\big)$. For real weights $S$ is real symmetric, hence diagonalisable, and if $v$ and $k$ are not parallel then $s_1>0>s_2$ by the Cauchy--Schwarz inequality. For $d=1$, $S=vk$ is a nonzero scalar. The eigenspaces of $\mathcal S$ are
\[
E_1=e_1\otimes\cc^t,\quad E_2=e_2\otimes\cc^t\quad\text{and}\quad E_0=K\otimes\cc^t,
\]
of dimensions $t$, $t$ and $t(d-2)$, for $d=1$ there is the single eigenspace $\cc^{1\times t}$. The components of $\hat q$ are $\hat q_i=(q\cdot e_i)\,e_i w^{\mathsf T}$ and $\hat q_0=q_Kw^{\mathsf T}$, where $q_K$ is the component of $q$ in $K$. They satisfy $\langle\hat q_i,\hat q_i\rangle=(q\cdot e_i)^2(w\cdot w)$ and $\langle\hat q_0,\hat q_0\rangle=(q_K\cdot q_K)(w\cdot w)$. So for general weights all components of $\hat q$ are nonzero and nonisotropic. We assume $w\cdot w\neq0$, the case of isotropic $w$ is a special stratum, treated in Section~\ref{subsec:isotropic}.

\begin{theorem}\label{thm:basecases}
Let $\EDdeg(t,d)$ denote the ED degree of $X_{t,d}$ for general weights. Then $\EDdeg(t,d)$ equals the ED degree of $X\cap V'$, where $V'$ is a nondegenerate $\mathcal S$-invariant subspace containing $\hat q$ with
\[
\dim(V'\cap E_1)=\dim(V'\cap E_2)=\min(t,2)\quad\text{and}\quad\dim(V'\cap E_0)=\begin{cases}0,&d\le2,\\1,&d\ge3.\end{cases}
\]
For $d=1$ there is no eigenspace $E_2$, and the condition on $E_2$ is omitted. In particular, $\EDdeg(t,d)$ equals its value at $(\min(t,2),\min(d,3))$, and $n'=\dim V'$ is given by:
\begin{center}
\begin{tabular}{c|ccc}
 & $d=1$ & $d=2$ & $d\ge3$\\\hline
$t=1$ & $1$ & $2$ & $3$\\
$t\ge2$ & $2$ & $4$ & $5$
\end{tabular}
\end{center}
\end{theorem}

\begin{proof}
For $d\ge3$, first discard the kernel directions on which $f$ does not depend. The function $f$ depends on $x_0\in E_0$ only through $\langle\hat q_0,x_0\rangle$, because $\mathcal S$ vanishes on $E_0$. Since $\hat q_0$ is nonisotropic, $E_0=\cc\hat q_0\perp(\hat q_0^\perp\cap E_0)$ with both pieces nondegenerate, and Lemma~\ref{lem:freefactor} removes the second piece. This leaves the subspace $E_1\oplus E_2\oplus\cc\hat q_0$ (or $E_1\oplus E_2$ if $d=2$, or $E_1$ if $d=1$). On it, Theorem~\ref{thm:stabilization} replaces $E_1$ and $E_2$ by planes containing $\hat q_1$ and $\hat q_2$ when $t\ge2$, and leaves them unchanged when $t=1$. For $d=1$ there is the single eigenspace $E_1$, and the conditions on $E_2$ and $E_0$ are void. For the last statement, in orthonormal coordinates adapted to the eigenspaces the hypersurface $X\cap V'$ is the one listed for $(\min(t,2),\min(d,3))$ in Section~\ref{subsec:normalforms}, and its coefficients are general when the weights are general. The ED degree of such a family is constant on a nonempty Zariski-open set of coefficients, so it depends only on $(\min(t,2),\min(d,3))$.
\end{proof}

\begin{remark}\label{rem:whyreduce}
Theorem~\ref{thm:basecases} is what makes the main identity computable. Without the reduction, the hypotheses of Lemmas~\ref{lem:singY} and~\ref{lem:A2} fail for large $t$ and $d$, for two reasons.
\begin{enumerate}
\item \emph{Large eigenspaces make $E_G$ infinite.} Let $x\in E_i$, $i\in\{1,2\}$, be isotropic with $\ell(x)\neq0$. Then $h(x)=s_i\,x\cdot x=0$, and $\nabla G(x)=h(x)\nabla\ell+\ell(x)\nabla h(x)=2s_i\ell(x)\,x$, so $[x]\in E_G$. The isotropic directions in $E_i$ form a quadric of dimension $t-2$ in $\pp(E_i)$, which is finite for $t\le2$ and infinite for $t\ge3$. On $E_i$ the form $h-s_i\,x\cdot x$ vanishes, so this is a local copy of the example $g=(w\cdot x)(x\cdot x)$ after Lemma~\ref{lem:singY}.
\item \emph{A large kernel puts singularities on $\Omega$ that Lemma~\ref{lem:A2} does not cover.} For $x\in E_0$ we have $h(x)=0$ and $\nabla h(x)=0$, so $\nabla G(x)=0$ and $\pp(E_0)\subset\Sigma_G$. If $\dim E_0\ge2$ then $\pp(E_0)$ meets $\Omega$. For $t\ge2$ the quadratic form $h$ has rank $2t\ge4$, so at such points with $\ell\neq0$ the local equation of $\Xbar$ is $bz^3+(\text{unit})\cdot h$ with a quadratic part of rank $2t$ in the directions transverse to $E_0$. This is not of the form $bz^3+y_1y_2$ required by Lemma~\ref{lem:A2}. For $t=1$ the form $h=(v\cdot x)(k\cdot x)$ has rank two and the lemma applies at the points with $\ell\neq0$, it fails at the points of $\pp(E_0)\cap\Omega$ where $\ell$ also vanishes, and such points exist when $d\ge5$.
\end{enumerate}
After the reduction both problems disappear: the nonzero eigenspaces have dimension at most two, and the kernel has dimension at most one and is spanned by the nonisotropic vector $\hat q_0$.
\end{remark}

\subsection{Normal forms of the six base cases}\label{subsec:normalforms}

Choose orthonormal coordinates on $V'$ adapted to the eigenspaces, with the first coordinate of each $V'\cap E_i$ along $\hat q_i$. Rescaling $x$ changes neither the ED degree nor the form of the equation (Proposition~\ref{prop:EDinvariant}), so we may also normalise $b$. The six base cases become the following hypersurfaces $X=V(b+g)$, with the standard metric. In each case the coefficients are general.
\begin{center}
\begin{tabular}{llll}
$(t,d)$ & $n$ & $g$ & ED degree\\\hline
$(1,1)$ & $1$ & $c\,x^3$ & $3$\\
$(1,2)$ & $2$ & $(p_1x_1+p_2x_2)(s_1x_1^2+s_2x_2^2)$ & $9$\\
$(1,3)$ & $3$ & $(p_1x_1+p_2x_2+p_0x_3)(s_1x_1^2+s_2x_2^2)$ & $12$\\
$(2,1)$ & $2$ & $p\,x_1(x_1^2+x_2^2)$ & $7$\\
$(2,2)$ & $4$ & $(p_1x_1+p_2x_3)\big(s_1(x_1^2+x_2^2)+s_2(x_3^2+x_4^2)\big)$ & $17$\\
$(2,3)$ & $5$ & $(c_1\xi_1+c_2\xi_2+c_3\xi_3)\big(\lambda_1(\xi_1^2+\eta_1^2)+\lambda_2(\xi_2^2+\eta_2^2)\big)$ & $20$
\end{tabular}
\end{center}
For $(2,3)$ we use coordinates $(\xi_1,\eta_1)$ on $V'\cap E_1$, $(\xi_2,\eta_2)$ on $V'\cap E_2$ and $\xi_3$ on $\cc\hat q_0$. 

We make precise the sense in which the coefficients are general. The weights determine the coefficients $(s_i,p_i)$, $(\lambda_i,c_i)$ only up to the order of the two nonzero eigenvalues and the signs of the $p_i$, since $p_i^2=(q\cdot e_i)^2(w\cdot w)$ and $p_0^2=(q_K\cdot q_K)(w\cdot w)$. Exchanging the two eigenspaces and reflecting coordinates are isometries, so these choices do not change the ED degree. Given a nonempty Zariski-open condition on the coefficients, we replace it by the intersection of its finitely many transforms under these changes. The symmetric condition is a Zariski-open condition on the weights, on the open set where $s_1\neq s_2$ and $s_1s_2\neq0$, because the symmetric functions of the pairs $(s_i,p_i^2)$ and $p_0^2$ are regular functions of the weights there. It is nonempty because every coefficient vector with $s_1s_2\neq0$ is attained. For $d\ge2$ take
\begin{align*}
v&=(\sqrt{s_1},\,i\sqrt{s_2},\,0,\dots,0),& k&=(\sqrt{s_1},\,-i\sqrt{s_2},\,0,\dots,0),\\
q&=(p_1,p_2,p_0,0,\dots,0),& w&=(1,0,\dots,0),
\end{align*}
omitting $p_0$ when $d=2$. Then $\sym(vk^{\mathsf T})=\operatorname{diag}(s_1,s_2,0,\dots,0)$, the eigenvectors are the first two coordinate vectors, and $q\cdot e_i=p_i$, $q_K\cdot q_K=p_0^2$ and $w\cdot w=1$. For $d=1$ take $v=1$, $k=s_1$, $q=p_1$ and the same $w$. So a nonempty Zariski-open condition on the coefficients holds for general weights.

The proof of Theorem~\ref{thm:main} is now reduced to computing the ED degrees of these six hypersurfaces, which we do in Section~\ref{sec:computations}.

%%%%%%%%%%%%%%%%
\section{Computations}\label{sec:computations}

We now compute the ED degrees of the six base cases of Section~\ref{subsec:normalforms} using Proposition~\ref{prop:master}. In each case we check the hypotheses of Section~\ref{sec:master}: that $E_G$ is finite, and that at each point of $\Sigma_G\cap\Omega$ the hypotheses of Lemma~\ref{lem:A2} hold. We then evaluate the three terms (A), (B) and (C). We write $\varepsilon_n=(-1)^{n-1}$ for the sign in Proposition~\ref{prop:master}.

\subsection{The case $(t,d)=(1,1)$: ED degree $3$}

Here $n=1$ and $g=cx^3$ with $c\neq0$. The hyperplane at infinity is the point $\pp^0$, and $G(1)=c\neq0$, so $V(G)=\emptyset$. Hence (A) is $3\chi(\pp^0)=3$, (B) is $0$, and $Y\subset\pp^1$ is the intersection of the three points of $\Xbar$ with the two points of $\Qbar$, which is empty for general $\beta$. So
\[
\EDdeg(X)=3+0-0=3.
\]
This is also clear directly: $X$ consists of three points, each of which is its own critical point.

\subsection{The case $(t,d)=(1,2)$: ED degree $9$}\label{subsec:9}

Here $n=2$ and $g=(p_1x_1+p_2x_2)(s_1x_1^2+s_2x_2^2)$ is a product of three linear forms, since $s_1x_1^2+s_2x_2^2=(\sqrt{s_1}x_1+i\sqrt{s_2}x_2)(\sqrt{s_1}x_1-i\sqrt{s_2}x_2)$.

\begin{proposition}\label{prop:9}
Suppose that $s_1s_2(s_1-s_2)(p_1^2+p_2^2)(s_1p_2^2+s_2p_1^2)\neq0$. Then $\EDdeg(X)=9$.
\end{proposition}

\begin{proof}
The cubic at infinity consists of the point $[p_2:-p_1]$, where $\ell=0$, and the two points $[x_1:x_2]$ with $s_1x_1^2+s_2x_2^2=0$. These three points are distinct because $s_1s_2\neq0$ and $s_1p_2^2+s_2p_1^2\neq0$. None is circular: $[p_2:-p_1]$ is circular exactly when $p_1^2+p_2^2=0$, and a root of $s_1x_1^2+s_2x_2^2$ is circular exactly when $s_1=s_2$. So $\Sigma_G=\emptyset$ and $V(G)\cap\Omega=\emptyset$, hence also $E_G=\emptyset$. By Lemma~\ref{lem:singY}, $Y$ is smooth, so it consists of $\chi_{2,3}(2)=6$ points. By Corollary~\ref{cor:cover}, (A) is $3(2-3)=-3$. Therefore
\[
\EDdeg(X)=-\big[-3+0-6\big]=9.\qedhere
\]
\end{proof}

This agrees with \eqref{eq:DHOST}. The curve $X$ is not a general plane cubic, since $f$ has no terms of degree one or two. But every binary cubic form is a product of three linear forms, so the cubic at infinity is as general as it can be: three distinct points, none of them circular. These are the conditions used in the proof of Proposition~\ref{prop:generalcubic}, so $X$ has the ED degree of a general plane cubic. A second proof uses only B\'ezout's theorem: two plane curves of degrees $a$ and $c$ with no common component meet in exactly $ac$ points of $\pp^2$, counted with multiplicity. A point $x\in X$ is critical when $x-u$ is parallel to $\nabla f(x)$, that is, when the determinant $(x_1-u_1)\partial_2f(x)-(x_2-u_2)\partial_1f(x)$ vanishes. This determinant is a polynomial of degree three in $x$. Indeed, its part of degree three is $x_1\partial_2g-x_2\partial_1g$, and this is not identically zero: otherwise $g$ would be invariant under rotations, hence a polynomial in $x\cdot x$, which is impossible in odd degree. So its zero set is a second cubic curve, the \emph{critical polar} of $u$. The two curves have no common component: $\Xbar$ is a smooth plane cubic by Lemma~\ref{lem:singXbar}, hence irreducible, and the critical polar is a different cubic, since it passes through $u$ and $X$ does not for general $u$. The critical points are the points of $X$ on the critical polar, and by B\'ezout's theorem the closures of the two curves meet in nine points of $\pp^2$, counted with multiplicity. None of them is at infinity. Indeed, a common point at infinity satisfies $g(x)=0$ and $x_1\partial_2g(x)-x_2\partial_1g(x)=0$, so $\nabla g(x)=\mu x$ with $\mu\,x\cdot x=3g(x)=0$ by Euler's identity, hence $\nabla g(x)=0$ or $x$ is isotropic, and both are excluded by the hypotheses. So there are at most nine critical points. For general $u$ the two curves meet transversely at each of them, because the ED correspondence $\{(x,u):x\in X,\ x-u\in\cc\nabla f(x)\}$ is smooth of dimension two, so by generic smoothness \cite[III, Corollary~10.7]{H77} its projection to the data space is unramified over a general point, compare \cite[Theorem~4.1]{DHOST16}. Hence there are exactly nine critical points.

\subsection{The case $(t,d)=(2,1)$: ED degree $7$}

Here $n=2$ and, after rescaling, $g=x_1(x_1^2+x_2^2)$. Since $x_1^2+x_2^2=(x_1+ix_2)(x_1-ix_2)$, this is again a product of three pairwise nonproportional linear forms, as in the running example of Section~\ref{sec:proj}. The difference from the case $(t,d)=(1,2)$ is that two of the forms are now isotropic: their zeros at infinity are the two circular points. The reason is that for $d=1$ the matrix $S$ is a scalar, so $h$ is a multiple of $x\cdot x$.

\begin{proposition}\label{prop:7}
$\EDdeg(X)=7$.
\end{proposition}

\begin{proof}
The cubic at infinity $V(X_1(X_1^2+X_2^2))$ consists of the point $[0:1]$ and the two circular points $[1:\pm i]$, which are distinct, so $\Sigma_G=\emptyset$. Now $\Omega\subset V(G)$, so $\partial Y=\Omega$ and (B) is $\chi(\Omega)=2$. At a circular point $x$ we have
\[
\nabla G(x)=(x_1^2+x_2^2)e_1+2x_1x=2x_1x,
\]
with $x_1\neq0$, so both circular points lie in $E_G$. In particular $E_G$ is finite. By Lemma~\ref{lem:singY}, $Y$ is smooth, so it consists of $6$ points, two of which are the circular points. By Corollary~\ref{cor:cover}, (A) is $3(2-3)=-3$. Therefore
\[
\EDdeg(X)=-\big[-3+2-6\big]=7.\qedhere
\]
\end{proof}

The comparison with the case $(t,d)=(1,2)$ is instructive. The only term that changes is (B): two of the six points in which a circle meets $\Xbar$ are forced to be the circular points, and they are not critical points. This is the mechanism of Example~\ref{ex:MRWchecks}(2).

\subsection{The case $(t,d)=(1,3)$: ED degree $12$}\label{subsec:12}

Here $n=3$ and $g=(p_1x_1+p_2x_2+p_0x_3)(s_1x_1^2+s_2x_2^2)$ is again a product of three linear forms. We treat a general product of three linear forms.

\begin{proposition}\label{prop:12}
Let $g=\ell_1\ell_2\ell_3$ with $\ell_i(x)=a_i\cdot x$, and let $\Gamma=(a_i\cdot a_j)$ be the Gram matrix. Suppose that $\det\Gamma\neq0$, that $\Gamma_{ii}\neq0$ for all $i$, and that every principal $2\times2$ minor of $\Gamma$ is nonzero. Then $\EDdeg(X)=12$.
\end{proposition}

\begin{proof}
Since $\det\Gamma=\det(a_1,a_2,a_3)^2\neq0$, the cubic at infinity $V(G)\subset\pp^2$ is a triangle of three lines $L_i=V(a_i\cdot X)$. Its vertex $L_i\cap L_j$ is the direction $a_i\times a_j$, and by the Lagrange identity
\[
(a_i\times a_j)\cdot(a_i\times a_j)=(a_i\cdot a_i)(a_j\cdot a_j)-(a_i\cdot a_j)^2,
\]
which holds for the bilinear dot product as a polynomial identity. So the hypothesis on the minors says that no vertex lies on the conic $\Omega$.

(A) By Example~\ref{ex:chi}(6), $\chi(\pp^2\setminus V(G))=0$, so $\chi(X)=0$. (Directly, the coordinates $y_i=\ell_i(x)$ identify $X$ with $\{y_1y_2y_3=-b\}\cong(\cc^*)^2$.)

(B) The dual conic of $\Omega$ is again given by the standard form, so the line $L_i$ is tangent to $\Omega$ exactly when $a_i\cdot a_i=0$. Since $\Gamma_{ii}\neq0$, each line meets $\Omega$ in two distinct points. These six points are distinct, since no vertex lies on $\Omega$. So $\partial Y$ consists of six points and (B) is $6$.

(C) The singular locus $\Sigma_G$ is the set of three vertices, which misses $\Omega$, so $\Sigma_G\cap\Omega=\emptyset$. Let $[x]\in E_G$. Then $[x]$ lies on exactly one line, say $L_1$, and $\nabla G(x)=\ell_2(x)\ell_3(x)\,a_1$. This is parallel to $x$ only if $x$ is a multiple of $a_1$, and then $\ell_1(x)=0$ gives $a_1\cdot a_1=0$, which is excluded. So $E_G=\emptyset$. By Lemma~\ref{lem:singY}, $Y$ is a smooth complete intersection of a quadric and a cubic in $\pp^3$, a curve of genus $4$, and $\chi(Y)=\chi_{2,3}(3)=-6$.

Therefore $\EDdeg(X)=0+6-(-6)=12$.
\end{proof}

For the attention case, the three dual vectors are $(\sqrt{s_1},\pm i\sqrt{s_2},0)$ and $(p_1,p_2,p_0)$. The conditions of Proposition~\ref{prop:12} are that $p_0s_1s_2\neq0$, that $s_1\neq s_2$, that $p\cdot p\neq0$, and that
\[
-4s_1s_2\neq0\quad\text{and}\quad(s_1-s_2)(p\cdot p)-\big(\sqrt{s_1}p_1\pm i\sqrt{s_2}p_2\big)^2\neq0.
\]
Each of these conditions holds for general coefficients (for the last, at $p_1=p_2=0$ the left side is $(s_1-s_2)p_0^2$).

\begin{remark}
The closure of $X$ is the classical cubic surface $y_1y_2y_3=cy_0^3$, which has three $A_2$ singularities, at the vertices of the triangle at infinity. They are not contained in $\Omega$, so they do not affect $Y$, but they show the same mechanism as the cases $(t,d)=(2,2)$ and $(2,3)$ below. When $d=2$, regarded in $\cc^3$ with an unused third coordinate, the three dual vectors are dependent: the three lines of the triangle pass through the point $[0:0:1]$, and after the free factor is removed (Lemma~\ref{lem:freefactor}) the cubic at infinity is three points of $\pp^1$. The value drops to $9$.
\end{remark}

\subsection{The case $(t,d)=(2,2)$: ED degree $17$}\label{subsec:17}

Here $n=4$ and $g=LH$, with
\[
L=p_1x_1+p_2x_3\quad\text{and}\quad H=s_1(x_1^2+x_2^2)+s_2(x_3^2+x_4^2)=x^{\mathsf T}\Lambda x,
\]
where $\Lambda=\operatorname{diag}(s_1,s_1,s_2,s_2)$.
Write $a=(p_1,0,p_2,0)$, so that $L(x)=a\cdot x$.

\begin{proposition}\label{prop:17}
Suppose that
\begin{equation}\label{eq:cond17}
s_1s_2(s_1-s_2)\,p_1p_2\,(p_1^2+p_2^2)\,(s_2p_1^2+s_1p_2^2)\neq0.
\end{equation}
Then $\EDdeg(X)=17$.
\end{proposition}

\begin{proof}
We use the plane $\Pi=V(L)\cong\pp^2$ inside $\Hinf=\pp^3$, with the basis $e_2$, $e_4$, $f=p_2e_1-p_1e_3$ of the corresponding subspace $a^\perp$. In this basis both $H$ and $N$ are diagonal:
\[
H|_\Pi=\operatorname{diag}\big(s_1,\ s_2,\ s_1p_2^2+s_2p_1^2\big)\quad\text{and}\quad N|_\Pi=\operatorname{diag}\big(1,\ 1,\ p_1^2+p_2^2\big).
\]
By \eqref{eq:cond17} both are nondegenerate, and the ratios of corresponding entries,
\[
s_1,\quad s_2\quad\text{and}\quad\frac{s_1p_2^2+s_2p_1^2}{p_1^2+p_2^2},
\]
are pairwise distinct: the third equals $s_1$ only if $p_1^2(s_2-s_1)=0$, and equals $s_2$ only if $p_2^2(s_1-s_2)=0$.

\emph{The singular locus at infinity.} Here $\nabla G=H\,a+2L\,\Lambda x$. Pairing with $x$ gives $x\cdot\nabla G=3LH$, so $\nabla G(x)=0$ forces $L(x)=0$ or $H(x)=0$. If $L(x)=0\neq H(x)$ then $\nabla G(x)=H(x)a\neq0$, and if $H(x)=0\neq L(x)$ then $\nabla G(x)=2L(x)\Lambda x\neq0$ since $\Lambda$ is invertible. Hence $\Sigma_G=V(L,H)$, the smooth conic $V(H|_\Pi)\subset\Pi$.

\emph{The points of $\Sigma_G\cap\Omega$.} This is the intersection of the two conics $V(H|_\Pi)$ and $V(N|_\Pi)$ in $\Pi$. In the diagonal coordinates $(y_1,y_2,y_3)$, the two equations are linear in $(y_1^2,y_2^2,y_3^2)$, and since the ratios are distinct they determine $(y_1^2:y_2^2:y_3^2)$ uniquely, with all three entries nonzero. So the conics meet in exactly the four points $(\pm y_1,\pm y_2,y_3)$. By B\'ezout's theorem the total intersection multiplicity is four, so the conics intersect transversely at each point. Transversality of $V(H|_\Pi)$ and $V(N|_\Pi)$ in $\Pi$ means that $\nabla L$, $\nabla H$ and $\nabla N=2x$ are independent, which is hypothesis~(2) of Lemma~\ref{lem:A2}, hypothesis~(1) is the smoothness of the conic $V(L,H)$.

\emph{Isotropic eigenpoints.} Let $[x]\in E_G$, so $[x]$ is a smooth point of $V(G)$. If $L(x)=0\neq H(x)$, then $\nabla G(x)=H(x)a$ is parallel to $x$, so $x$ is a multiple of $a$, and $L(x)=0$ gives $a\cdot a=p_1^2+p_2^2=0$, which is excluded. If $H(x)=0\neq L(x)$, then $\nabla G(x)=2L(x)\Lambda x$ is parallel to $x$, so $x$ is an eigenvector of $\Lambda$. The isotropic eigenvectors are $(1,\pm i,0,0)$ and $(0,0,1,\pm i)$, and $L$ takes the values $p_1$ and $p_2$ on them, which are nonzero. So $E_G$ consists of these four points.

\emph{Term (A).} $V(G)=V(L)\cup V(H)$ is the union of a plane ($\chi=3$) and the smooth quadric surface $V(H)$ ($\chi=4$), meeting in a smooth conic ($\chi=2$). So $\chi(V(G))=5$ and, by Corollary~\ref{cor:cover}, $\chi(X)=3(4-5)=-3$.

\emph{Term (B).} $\partial Y=V(G)\cap\Omega=A\cup\Delta$ with $A=V(L,N)$ and $\Delta=V(H,N)$. Since $N|_\Pi$ is nondegenerate, $A$ is a smooth conic, with $\chi(A)=2$. On $\Delta$ we may replace $H$ by $H-s_1N=(s_2-s_1)(X_3^2+X_4^2)$, so
\[
\Delta=V\big(X_1^2+X_2^2,\ X_3^2+X_4^2\big)=\bigcup_{\epsilon,\delta=\pm1}\{X_1=\epsilon iX_2,\ X_3=\delta iX_4\}.
\]
This is a cycle of four lines: two lines meet in one point when they share a value of $\epsilon$ or of $\delta$, and are disjoint otherwise. The four intersection points are exactly the four isotropic eigenpoints, and $\chi(\Delta)=4\cdot2-4=4$. Finally $A\cap\Delta=\Sigma_G\cap\Omega$ is four points. Hence (B) is $2+4-4=2$.

\emph{Term (C).} By Lemma~\ref{lem:singY}, $\Sing(Y)=\Sigma_G\cap\Omega$, which is four points, and by Lemma~\ref{lem:A2} each is an $A_2$ singularity of the surface $Y$. By Lemma~\ref{lem:correction}, $\chi(Y)=\chi_{2,3}(4)-2\cdot4=24-8=16$.

Therefore
\[
\EDdeg(X)=-\big[-3+2-16\big]=17.\qedhere
\]
\end{proof}

\subsection{The case $(t,d)=(2,3)$: ED degree $20$}\label{subsec:20}

Here $n=5$, with coordinates $x=(\xi_1,\xi_2,\xi_3,\eta_1,\eta_2)$, and $g=LH$ with
\[
L=c_1\xi_1+c_2\xi_2+c_3\xi_3\quad\text{and}\quad H=\lambda_1(\xi_1^2+\eta_1^2)+\lambda_2(\xi_2^2+\eta_2^2)=x^{\mathsf T}\Lambda x.
\]
The diagonal matrix $\Lambda$ has eigenvalues $\lambda_1$ on $E_{\lambda_1}=\Span(\xi_1,\eta_1)$, $\lambda_2$ on $E_{\lambda_2}=\Span(\xi_2,\eta_2)$, and $0$ on the kernel line spanned by the $\xi_3$-direction, which defines a point $\kappa\in\Hinf$. Put $c=(c_1,c_2,c_3,0,0)$ and
\[
B(\mu)=\lambda_1\lambda_2-\mu\Big(\lambda_1\Big(1+\frac{c_2^2}{c_3^2}\Big)+\lambda_2\Big(1+\frac{c_1^2}{c_3^2}\Big)\Big)+\mu^2\,\frac{c_1^2+c_2^2+c_3^2}{c_3^2}.
\]

\begin{proposition}\label{prop:20}
Suppose that
\begin{equation}\label{eq:cond20}
\lambda_1\lambda_2(\lambda_1-\lambda_2)\,c_1c_2c_3\,(c_1^2+c_2^2+c_3^2)\,\operatorname{disc}(B)\neq0.
\end{equation}
Then $\EDdeg(X)=20$.
\end{proposition}

Condition \eqref{eq:cond20} holds for general coefficients. This is clear for every factor except the discriminant, and for $c_1=c_2=0$ we have $B(\mu)=(\lambda_1-\mu)(\lambda_2-\mu)$, with discriminant $(\lambda_1-\lambda_2)^2$, so the discriminant is not identically zero.

\begin{proof}
Let $\Pi=V(L)\cong\pp^3$ inside $\Hinf=\pp^4$. On $\Pi$ we use the coordinates $(\xi_1,\xi_2,\eta_1,\eta_2)$, eliminating $\xi_3=-(c_1\xi_1+c_2\xi_2)/c_3$. Then $H|_\Pi$ is the nondegenerate form $\lambda_1(\xi_1^2+\eta_1^2)+\lambda_2(\xi_2^2+\eta_2^2)$, and a direct computation of the determinant of the pencil gives
\[
\det\big(H|_\Pi-\mu N|_\Pi\big)=(\lambda_1-\mu)(\lambda_2-\mu)\,B(\mu).
\]
We have $B(\lambda_1)=\lambda_1c_1^2(\lambda_1-\lambda_2)/c_3^2$ and $B(\lambda_2)=\lambda_2c_2^2(\lambda_2-\lambda_1)/c_3^2$, which are nonzero, and $B$ has nonzero leading coefficient and nonzero discriminant. So by \eqref{eq:cond20} the four roots of the pencil determinant are distinct.

\emph{The singular locus at infinity.} As in the case $(t,d)=(2,2)$, $x\cdot\nabla G=3LH$. If $L(x)=0\neq H(x)$ then $\nabla G(x)=H(x)c\neq0$. If $H(x)=0\neq L(x)$ then $\nabla G(x)=2L(x)\Lambda x$, which vanishes exactly when $x$ is in the kernel of $\Lambda$, that is, at $\kappa$, and indeed $H(\kappa)=0$. Hence
\[
\Sigma_G=V(L,H)\cup\{\kappa\}.
\]
The point $\kappa$ is not on $\Omega$, since $\kappa\cdot\kappa=1$. The surface $V(L,H)$ is the smooth quadric $V(H|_\Pi)\subset\Pi$.

\emph{The curve $C=\Sigma_G\cap\Omega$.} This is $V(H|_\Pi,N|_\Pi)\subset\Pi\cong\pp^3$, the base locus of a pencil of quadrics whose determinant has four distinct roots. Such a base locus is smooth. This is part of the classical theory of pencils of quadrics (Segre, see \cite[Lecture~22]{H92}), and the proof is short. Let $\mu_1,\dots,\mu_4$ be the four roots. Since $N|_\Pi$ is nondegenerate, they are the eigenvalues of an operator that is self-adjoint for $N|_\Pi$, as they are distinct, its eigenvectors are pairwise orthogonal and nonisotropic, as in Section~\ref{sec:reduction}. In the corresponding coordinates $N|_\Pi=\sum_iy_i^2$ and $H|_\Pi=\sum_i\mu_iy_i^2$. At a point $y$ the two gradients are $2(y_i)_i$ and $2(\mu_iy_i)_i$. They are proportional only if all nonzero $y_i$ have the same $\mu_i$, that is, only if exactly one $y_i$ is nonzero, and such a point does not satisfy $N=0$. So the gradients are independent along $C$, and $C$ is a smooth complete intersection of two quadrics, that is, an elliptic quartic curve: by adjunction its canonical bundle is $\OO(2+2-4)|_C$, which is trivial. So $\chi(C)=0$ and $\deg C=4$. Smoothness of $C$ as a complete intersection in $\Pi$ means that $\nabla L$, $\nabla H$ and $\nabla N$ are independent along $C$, which gives both hypotheses of Lemma~\ref{lem:A2} at every point of $C$.

\emph{Isotropic eigenpoints.} As in the case $(t,d)=(2,2)$: on $V(L)\setminus V(H)$ an eigenpoint would be a multiple of $c$, forcing $c\cdot c=0$, which is excluded. On $V(H)\setminus V(L)$, $\nabla G=2L\Lambda x$ is a nonzero multiple of $x$ exactly when $x$ is an eigenvector of $\Lambda$ with nonzero eigenvalue. The isotropic ones are the two isotropic lines in each of $E_{\lambda_1}$ and $E_{\lambda_2}$, where $L$ takes the nonzero values $c_1$ and $c_2$. So $E_G$ consists of four points.

\emph{Term (A).} $V(L)\cong\pp^3$ has $\chi=4$. The quadric $V(H)\subset\pp^4$ has rank four, so it is a cone with vertex $\kappa$ over a smooth quadric surface, projection from $\kappa$ makes $V(H)\setminus\{\kappa\}$ a $\cc$-bundle over a smooth quadric surface, so $\chi(V(H))=1+4=5$. Since $L(\kappa)=c_3\neq0$, the intersection $V(L,H)$ is a smooth quadric surface, with $\chi=4$. Hence $\chi(V(G))=4+5-4=5$ and $\chi(X)=3(5-5)=0$ by Corollary~\ref{cor:cover}.

\emph{Term (B).} $\partial Y=V(G)\cap\Omega=A\cup\Delta$ with $A=V(L,N)$ and $\Delta=V(H,N)$. Since $c\cdot c\neq0$, $N|_\Pi$ is nondegenerate and $A$ is a smooth quadric surface, with $\chi(A)=4$. Also $A\cap\Delta=C$, with $\chi(C)=0$. To compute $\chi(\Delta)$, put $a_1=\xi_1^2+\eta_1^2$, $a_2=\xi_2^2+\eta_2^2$ and $a_3=\xi_3^2$. The equations $N=a_1+a_2+a_3=0$ and $H=\lambda_1a_1+\lambda_2a_2=0$ force
\[
(a_1,a_2,a_3)=k\,(\lambda_2,\ -\lambda_1,\ \lambda_1-\lambda_2)
\]
for some $k$, where $k$ is defined up to the scaling of homogeneous coordinates. The locus $k=0$ is $\{\xi_3=0,\ a_1=a_2=0\}$, which is a cycle of four lines exactly as in the case $(t,d)=(2,2)$, with $\chi=4$. On the locus $k\neq0$ we have $\xi_3\neq0$, and we scale so that $\xi_3=1$. Then $a_1=\lambda_2/(\lambda_1-\lambda_2)$ and $a_2=-\lambda_1/(\lambda_1-\lambda_2)$ are nonzero constants. Each equation $\xi_i^2+\eta_i^2=(\xi_i+i\eta_i)(\xi_i-i\eta_i)=a_i$ defines a copy of $\cc^*$, so this locus is $\cc^*\times\cc^*$, with $\chi=0$. Hence $\chi(\Delta)=4$. Hence (B) is $4+4-0=8$.

\emph{Term (C).} By Lemma~\ref{lem:singY}, $\Sing(Y)=C$, and by Lemma~\ref{lem:A2}, $Y$ has a transverse $A_2$ singularity along $C$. By Lemma~\ref{lem:correction}(2), with $\chi(C)=0$ and $e=4$,
\[
\chi(Y)=\chi_{2,3}(5)-0+6\cdot4=-36+24=-12.
\]

Therefore
\[
\EDdeg(X)=0+8-(-12)=20.\qedhere
\]
\end{proof}

\subsection{Proof of the main theorem}

\begin{proof}[Proof of Theorem~\ref{thm:main}]
By Theorem~\ref{thm:basecases}, $\EDdeg(t,d)$ equals the ED degree of the corresponding base case in Section~\ref{subsec:normalforms}, for general weights. The base cases have ED degrees $3$, $9$, $12$, $7$, $17$ and $20$ by the computations above, whose hypotheses are nonempty Zariski-open conditions on the coefficients. These pull back to nonempty Zariski-open conditions on the weights, by the discussion following the table in Section~\ref{subsec:normalforms}.
\end{proof}

\subsection{A special stratum: isotropic readout}\label{subsec:isotropic}

The conditions of Theorem~\ref{thm:main} exclude special values of the weights, and on such strata the ED degree can drop further. We give one example, which shows the same mechanism in its simplest form. It is a stratum of complex weights only: a nonzero real vector $w$ is not isotropic.

\begin{proposition}\label{prop:isotropic}
Let $d=1$, $t\ge2$ and $vkq\neq0$, and suppose that $w\neq0$ is isotropic, $w\cdot w=0$. Then $\EDdeg(X)=3$.
\end{proposition}

\begin{proof}
Here $\mathcal S$ is a nonzero scalar, with the single eigenspace $E_1=\cc^{1\times t}$ of dimension $t\ge2$, and $\hat q=qw^{\mathsf T}\neq0$ is isotropic. By Theorem~\ref{thm:stabilization}, $\EDdeg(X)=\EDdeg(X\cap V')$ for a nondegenerate plane $V'$ containing $\hat q$. Choose orthonormal coordinates $(x_1,x_2)$ on $V'$ such that $\hat q$ is a multiple of $(1,i)$. In the isotropic coordinates $y=x_1+ix_2$, $y'=x_1-ix_2$ on this plane, which are independent linear coordinates, we have $x\cdot x=yy'$, and after rescaling $g=y^2y'$. The cubic at infinity consists of the two circular points, and $y^2$ is a double factor.

(A) $V(G)$ is two points, so $\chi(X)=3(2-2)=0$. (B) As a set, $V(G)=\Omega$, so (B) is $2$. (C) At the circular point $\{y=0\}$, $\Sigma_G=\{y=0\}$ and $\Xbar$ has the cusp $bz^3+y^2\cdot(\text{unit})=0$ by \eqref{eq:localinfinity}. The tangent line of $\Qbar$ at this point is not the cusp tangent $\{y=0\}$ for general $\beta$. Since $\Qbar$ is smooth there and the cusp is a point of multiplicity two of $\Xbar$, the two curves meet there with multiplicity exactly $2$. At the other circular point, $V(G)$ is smooth, and $Y$ is transverse there for general $\beta$. By B\'ezout's theorem the remaining $6-2-1=3$ intersections are affine, and for general $\beta$ they are three distinct points, by the Bertini step in the proof of Lemma~\ref{lem:singY}. So $Y$ consists of $5$ distinct points, and
\[
\EDdeg(X)=-\big[0+2-5\big]=3.\qedhere
\]
\end{proof}

%%%%%%%%%%%%%%%%
\section{Where do the missing critical points go?}\label{sec:defect}

A general cubic hypersurface in $\cc^4$ has $45$ ED critical points, while the attention boundary at $(t,d)=(2,2)$ has $17$. Proposition~\ref{prop:master} computes both numbers as a sum of three terms, so we can compare them term by term. Table~\ref{tab:defect} lists the terms for the general cubic (Proposition~\ref{prop:generalcubic}) and for the attention base cases.

\begin{table}[h]
\begin{tabular}{cc|ccc|c}
$n$ & & (A) & (B) & (C) & $\EDdeg$\\\hline
$2$ & general cubic & $-3$ & $0$ & $6$ & $9$\\
$2$ & $(1,2)$ & $-3$ & $0$ & $6$ & $9$\\
$2$ & $(2,1)$ & $-3$ & $2$ & $6$ & $7$\\\hline
$3$ & general cubic & $9$ & $6$ & $-6$ & $21$\\
$3$ & $(1,3)$ & $0$ & $6$ & $-6$ & $12$\\\hline
$4$ & general cubic & $-15$ & $-6$ & $24$ & $45$\\
$4$ & $(2,2)$ & $-3$ & $2$ & $16$ & $17$\\\hline
$5$ & general cubic & $33$ & $24$ & $-36$ & $93$\\
$5$ & $(2,3)$ & $0$ & $8$ & $-12$ & $20$
\end{tabular}
\medskip
\caption{The three terms of Proposition~\ref{prop:master}, for a general cubic and for the attention base cases. Here $\EDdeg=(-1)^{n-1}[(A)+(B)-(C)]$.}\label{tab:defect}
\end{table}

For $n=4$ the loss $45-17=28$ splits as
\[
28=\underbrace{12}_{\rm(A)}+\underbrace{8}_{\rm(B)}+\underbrace{8}_{\rm(C)},
\]
and for $n=5$ the loss $93-20=73$ splits as $33+16+24$. Each term has a geometric meaning.
\begin{enumerate}
\item[(A)] \emph{The cubic at infinity is reducible.} For a general cubic, $V(G)$ is a smooth cubic hypersurface. For attention it is the union $V(\ell)\cup V(h)$ of a hyperplane and a quadric, whose complement has an Euler characteristic that is much smaller in absolute value. By Corollary~\ref{cor:cover} this term counts the topology of the asymptotic directions of $X$.
\item[(B)] \emph{The cubic at infinity has special contact with the isotropic quadric.} For a general cubic, $V(G)\cap\Omega$ is a smooth complete intersection, for $n=4$ it is a curve of genus $4$. For attention with $n=4$, the quadric $V(h)$ meets $\Omega$ in four lines forming a quadrilateral, because $h-s_i\,x\cdot x$ is degenerate, and the four isotropic eigenpoints are its vertices. For $n=5$ the intersection is a surface that contains this quadrilateral.
\item[(C)] \emph{Every sphere section is singular at infinity.} The singular locus of $V(G)$ meets $\Omega$, and there every sphere section $Y$ acquires transverse $A_2$ singularities. For $n=4$ these are four isolated points, each lowering $\chi(Y)$ by $2$, for $n=5$ they form an elliptic quartic curve, and the correction is twice the degree of $\OO_C(3)$.
\end{enumerate}
For $n=3$ the whole difference $21-12=9$ comes from (A): the cubic at infinity is a triangle of lines rather than a smooth cubic curve. For $n=2$ the whole difference $9-7=2$ comes from (B): the circular points lie on the cubic at infinity.

We stress that this is a decomposition of Euler characteristics, not a count of $28$ critical points ``lost at infinity''.

%%%%Bibliography

\end{document}